\documentclass[11pt,a4paper]{article}
\usepackage[T1]{fontenc}
\usepackage{lmodern}
\usepackage[a4paper,margin=29mm]{geometry}
\usepackage{amsmath,amssymb,amsthm,mathtools}
\usepackage{needspace}
\usepackage[unicode,hidelinks]{hyperref}
\newcommand{\paperkeywords}{Levine--Tristram signature, boundary slope, nonorientable spanning surface, knot concordance, concordance crosscap number}
\hypersetup{
  pdftitle={Antipodal Levine--Tristram signatures, boundary slopes, and the crosscap numbers of a knot},
  pdfauthor={Koki Yanagida},
  pdfsubject={Antipodal signatures and crosscap numbers},
  pdfkeywords={\paperkeywords}
}

\newcommand{\ZZ}{\mathbb Z}
\newcommand{\CC}{\mathbb C}
\newcommand{\im}{\operatorname{im}}
\newcommand{\sgn}{\operatorname{sign}}

\theoremstyle{definition}
\newtheorem{theorem}{Theorem}[section]
\newtheorem{proposition}[theorem]{Proposition}
\newtheorem{lemma}[theorem]{Lemma}
\newtheorem{corollary}[theorem]{Corollary}
\newtheorem{definition}[theorem]{Definition}
\theoremstyle{remark}
\newtheorem{remark}[theorem]{Remark}
\numberwithin{equation}{section}
\title{Antipodal Levine--Tristram signatures, boundary slopes, and the crosscap numbers of a knot}
\author{Koki Yanagida\\
  {\small Department of Mathematics, Information Science and Engineering}\\
  {\small Faculty of Science and Engineering, Saga University}\\
  {\small 1 Honjo-machi, Saga, 840-8502, Japan}\\
  {\small\href{mailto:yngdk127@cc.saga-u.ac.jp}{\texttt{yngdk127@cc.saga-u.ac.jp}}}}
\date{}

\begin{document}
\maketitle

\begin{abstract}
We extend the \mbox{Gordon--Litherland} inequality to the difference between a knot's \mbox{Levine--Tristram} signatures at antipodal points.
We give three applications to the concordance crosscap number $\gamma_c$.
First, $\gamma_c$ takes each value $N\ge2$ on infinitely many $(N+1)$-strand pretzel knots, as Jabuka conjectured.
Second, $\gamma_c$ is additive on $(p,r)$-cables for fixed coprime $p,r>1$ with $p$~even.
Third, $\gamma_c$ can lie arbitrarily far from both the three- and four-dimensional crosscap numbers, answering a question of Jabuka.
\par\smallskip
{\raggedright
\par}
\end{abstract}

\pdfbookmark[1]{Introduction}{intro}
\section*{Introduction}
\begingroup
\renewcommand{\theequation}{\arabic{equation}}
\clubpenalty=10000
\widowpenalty=10000

Gordon and Litherland gave a formula for the ordinary signature $\sigma(K)$ of a knot $K$ in terms of a spanning surface that need not be orientable.
Let $F\subset S^3$ be a compact connected spanning surface for $K$, with boundary slope $2m$ and Gordon--Litherland form $G_F$.
Here $2m$ is the linking number of $K$ with its push-off along $F$ (see Section~\ref{sec:cut}).
With this convention, the normal Euler number of $F$ is $e(F)=-2m$.
The Gordon--Litherland formula~\cite[Corollary~5]{GL} and the bound $|\sgn G_F|\le b_1(F)$ give
\begin{equation}\label{eq:intro-gl}
  \sigma(K)=\sgn G_F-m,\qquad
  |\sigma(K)+m|\le b_1(F).
\end{equation}

For $\theta\in\mathbb R$, let $\sigma_K(\theta)$ denote the Levine--Tristram signature of $K$ at $e^{\sqrt{-1}\theta}$.
We use the signature of the defining Hermitian matrix even when the matrix is singular (see Section~\ref{sec:signature}).
To compare the signatures at the antipodal points $\pm e^{\sqrt{-1}\theta}$, set
\[
  \sigma_K^{\mathrm{ant}}(\theta)=\sigma_K(\theta)-\sigma_K(\theta+\pi),\qquad
  \kappa_m(\theta)=m-\lfloor m\theta/\pi\rfloor-\lceil m\theta/\pi\rceil.
\]
We call $\sigma_K^{\mathrm{ant}}(\theta)$ the \emph{antipodal \mbox{Levine--Tristram} signature} of $K$ at $e^{\sqrt{-1}\theta}$.
The term $\kappa_m(\theta)$ accounts for the boundary slope $2m$.

\Needspace{9\baselineskip}
Our main result extends~\eqref{eq:intro-gl} to antipodal Levine--Tristram signatures.
For each \mbox{$0<\theta<\pi$}, we use the intersection pairing with local coefficients on the orientation double cover of $F$ to construct a Hermitian form $h_F(e^{\sqrt{-1}\theta})$ (Definition~\ref{def:form}).
The identity below holds for every such $F$ (Theorem~\ref{thm:bound}),
and the inequality holds when $F$ is nonorientable (Corollary~\ref{cor:flow-bound}).
\begin{equation}\label{eq:intro-ant}
  \sigma_K^{\mathrm{ant}}(\theta)=\sgn h_F(e^{\sqrt{-1}\theta})
    +\kappa_m(\theta),\qquad
  \left|\sigma_K^{\mathrm{ant}}(\theta)-m\left(1-\frac{2\theta}{\pi}\right)\right|<b_1(F).
\end{equation}
As $\theta\to\pi-0$, we have $\sigma_K^{\mathrm{ant}}(\theta)\to\sigma(K)$.
Thus for nonorientable $F$, the inequality in~\eqref{eq:intro-ant} yields the one in~\eqref{eq:intro-gl}.

\Needspace{7\baselineskip}
We now ask which linear combinations of signatures admit a bound like the one in~\eqref{eq:intro-ant}.
Given a finite complex linear combination $L$ of the values $\sigma_K(\theta)$, we seek constants $a$ and $c$ such that
\begin{equation}\label{eq:intro-linear}
  |L(K)-am|\le c\,b_1(F)\qquad (a\in\mathbb C,\ c\ge0)
\end{equation}
for every knot $K$ and every connected nonorientable spanning surface $F$ for $K$ with boundary slope $2m$.
Theorem~\ref{thm:linear} shows that such constants exist if and only if $L$ is a finite linear combination of the differences $\sigma_K^{\mathrm{ant}}(\theta)$ with $\pi/2<\theta\le\pi$.

Let $\ell\ge2$ and $0\le w<\ell$ be integers. For $\theta\in\mathbb R$, consider the Fourier sum of the signatures at $\ell$ equally spaced points on the unit circle,
\[
  L(K)=\sum_{j=0}^{\ell-1}e^{2\pi\sqrt{-1}wj/\ell}
    \sigma_K\left(\theta+\frac{2\pi j}{\ell}\right).
\]
For $(\ell,w)=(2,1)$, we have $L(K)=\sigma_K^{\mathrm{ant}}(\theta)$.
In~\eqref{eq:intro-linear} we now allow $a$ to depend on the angle of rotation $\theta$, but we require the same $c$ for all $\theta\in\mathbb R$ and all pairs $(K,F)$.
Theorem~\ref{thm:fourier} shows that such a bound holds if and only if $\ell$ is even and $w$ is odd.
The theorem determines $a$ for each $\theta$ and gives the best uniform constant $c$.
For this choice of $a$, it also gives the best constant for each fixed pair $(\theta,m)$.

\Needspace{6\baselineskip}
\medskip
The inequality in~\eqref{eq:intro-ant} also gives a lower bound for the first Betti number of a nonorientable spanning surface.
In Section~\ref{sec:crosscap} we apply this bound to crosscap numbers.
The \emph{crosscap number} $\gamma_3(K)$ of a knot $K$ is the minimum of $b_1(F)$ over all connected nonorientable surfaces $F$ in $S^3$ spanning $K$~\cite{Clark1978}.
The \emph{concordance crosscap number} $\gamma_c(K)$, introduced by Zhang~\cite[Definition~2.3]{Zhang}, is the minimum of $\gamma_3(J)$ over all knots $J$ smoothly concordant to $K$.
Livingston~\cite[Theorem~1]{Livingston2008} gave a sufficient condition for $\gamma_c(K)\ge2$ in terms of the ordinary signature and the Alexander polynomial.

To eliminate $m$, which depends on the surface, we combine the bounds obtained by taking two one-sided limits in~\eqref{eq:intro-ant}.
This gives a lower bound for $\gamma_3(K)$.
Since the one-sided limits of the signature function are concordance invariants, the same bound holds for $\gamma_c(K)$.
In Proposition~\ref{prop:two-extreme} we use this observation to give a sufficient condition for $\gamma_c(K)=\gamma_3(K)$.

Fix an integer $N\ge2$ and consider pretzel knots $P(a_1,\ldots,a_{N+1})$ with nonzero twist parameters, exactly one of which is even.
Jabuka~\cite[Conjecture~1.11]{Jabuka} conjectured that infinitely many such knots have $\gamma_c=N$.
By a theorem of Ichihara and Mizushima~\cite[Theorem~1.2(a)]{IchiharaMizushima}, any nontrivial knot of this form has crosscap number $N$ if $|a_i|\ge2$ for all $i$.
Jabuka proved the conjecture for $N=2,3$~\cite[Theorem~1.9]{Jabuka}.
His proof uses the rational Witt span, which gives a lower bound for $\gamma_c$ but never exceeds $3$~\cite[Theorem~1.4]{Jabuka}.
For $N\ge4$, this bound alone cannot establish $\gamma_c\ge N$.
We prove the conjecture using Proposition~\ref{prop:two-extreme}.
For every odd integer $r\ge3$, Theorem~\ref{thm:pretzel} shows that the knots
\[
  P_k=P(2kr,\underbrace{r,\ldots,r}_{N\text{ copies}})\qquad(k=1,2,\ldots)
\]
represent distinct concordance classes and satisfy $\gamma_c(P_k)=\gamma_3(P_k)=N$.

\Needspace{6\baselineskip}
Proposition~\ref{prop:two-extreme} also applies to connected sums of cables with even winding number.
Let $h\ge1$ and $r>1$ be integers with $\gcd(2h,r)=1$.
For any knots $J_1,\ldots,J_d$ with $d\ge1$, let $K=(J_1)_{2h,r}\#\cdots\#(J_d)_{2h,r}$ be the connected sum of their $(2h,r)$-cables.
By Theorem~\ref{thm:cable},
\[
  \gamma_c(K)=\gamma_3(K)=d\,\gamma_3(T(2h,r)),
\]
independently of the choice of the companions $J_1,\ldots,J_d$.

\Needspace{8\baselineskip}
The \emph{four-dimensional crosscap number} $\gamma_4(K)$, also called the \emph{smooth nonorientable $4$-genus}, is the minimum of $b_1(F)$ over all connected nonorientable surfaces $F$ smoothly and properly embedded in $B^4$ with boundary $K$.\footnote{We follow Jabuka's conventions~\cite[\S 1.1]{Jabuka}.
For the unknot $U$ we have $\gamma_3(U)=1$, and for a slice knot $K$ we have $\gamma_c(K)=\gamma_4(K)=1$.
Clark~\cite[p.~115]{Clark1978} sets $\gamma_3(U)=0$, and Zhang~\cite[Remark~2.4]{Zhang} sets $\gamma_c(K)=\gamma_4(K)=0$ for slice knots.}
The three crosscap numbers satisfy
\[
  \gamma_3(K)\ge\gamma_c(K)\ge\gamma_4(K)\ge1.
\]
\par\Needspace{8\baselineskip}
Jabuka~\cite[Question~1.12]{Jabuka} asked whether the two differences $\gamma_3(K)-\gamma_c(K)$ and \mbox{$\gamma_c(K)-\gamma_4(K)$} can be made arbitrarily large simultaneously.
Corollary~\ref{cor:jabuka} gives an affirmative answer.
We first use Theorem~\ref{thm:cable} to compute $\gamma_c$ for connected sums of copies of $T(4,3)$.
We then increase $\gamma_3$ by taking a connected sum with a slice knot, leaving the other two crosscap numbers unchanged.
\endgroup

\Needspace{6\baselineskip}
\medskip
\pdfbookmark[2]{Organization of the paper}{organization}
\noindent\textbf{Organization of the paper.}\quad
In Section~\ref{sec:form} we construct the Hermitian form $h_F(\omega)$ associated with a spanning surface $F$ and estimate its rank.
In Section~\ref{sec:signature} we derive~\eqref{eq:intro-ant} by writing $\sgn h_F(\omega)$ as a sum of two signatures.
The first comes from a Seifert surface for $K$ and the second from a surface spanning the unknot.
We compute the latter signature in Appendix~\ref{sec:unknot}.
In Section~\ref{sec:linear} we extend the inequality in~\eqref{eq:intro-ant} to linear combinations of signatures.
In Section~\ref{sec:crosscap} we apply the inequality to crosscap numbers.
Sections~\ref{sec:linear} and~\ref{sec:crosscap} can be read independently of each other.

\Needspace{8\baselineskip}
\medskip
\pdfbookmark[2]{Use of generative AI}{ai-use}
\noindent\textbf{Use of generative AI.}\quad
The author used OpenAI's ChatGPT (\mbox{GPT-6.2 Astra} and \mbox{GPT-6.3 Astra}) and Anthropic's \mbox{Claude Opus 5.5} to search the literature, examine proofs, and assist with calculations.
The author also used these tools to draft and revise the manuscript and to translate it into English.
Discussions with ChatGPT helped the author draw on earlier work to choose the knots used in the proofs in Sections~\ref{sec:linear} and~\ref{sec:crosscap}.
These discussions also helped the author analyze the example in Corollary~\ref{cor:jabuka}.
The author takes full responsibility for the contents of this paper.

\Needspace{11\baselineskip}
\section{\texorpdfstring{The Hermitian form $h_F$ of a spanning surface $F$}{The Hermitian form h\_F of a spanning surface F}}\label{sec:form}
Let $p_2$ be the covering map of the double cyclic cover of a knot exterior.
Regard a spanning surface $F$ as a properly embedded surface in the exterior.
Even if $F$ is nonorientable, its preimage $p_2^{-1}(F)$ under $p_2$ is orientable.
We construct the Hermitian form $h_F(\omega)$ in~\eqref{eq:intro-ant} using the intersection pairing with local coefficients on $p_2^{-1}(F)$ and the nontrivial deck transformation.

\subsection{\texorpdfstring{Construction of $h_F$}{Construction of h\_F}}\label{sec:cut}
Let $K\subset S^3$ be an oriented knot with exterior $E_K$, positive meridian $\mu$, and preferred longitude $\lambda_0$~\cite[Definition~1.6, Theorem~1.7]{Lickorish}.
We write $\varphi\colon\pi_1(E_K)\to\ZZ,\ g\mapsto\operatorname{lk}(g,K)$ for the linking number homomorphism and use the same notation for the induced homomorphism $\varphi\colon H_1(E_K;\ZZ)\to\ZZ$.

We identify a compact connected spanning surface $F$ for $K$ with $F\cap E_K$ and orient $\partial F$ to agree with $K$.
The collar of $K$ in the original surface shows that $\partial F$ is a parallel of $K$, so the coefficient of $[\lambda_0]$ in $[\partial F]$ is $1$.
The mod~$2$ reduction of $[\partial F]$ is the boundary of the mod~$2$ fundamental class of $F$ and hence vanishes in $H_1(E_K;\ZZ/2)$.
Thus $\varphi(\partial F)$ is even, and we can write
\[
 [\partial F]=[\lambda_0]+2m[\mu]\quad\text{in }H_1(\partial E_K;\ZZ),
 \qquad 2m=\varphi(\partial F)\quad(m\in\ZZ).
\]
We call $2m$ the \emph{boundary slope} of $F$.

We denote the double cyclic cover corresponding to $\Gamma=\varphi^{-1}(2\ZZ)\subset\pi_1(E_K)$ and its nontrivial deck transformation by
\[
 p_2\colon E_2\longrightarrow E_K,\qquad \iota\colon E_2\longrightarrow E_2.
\]

Set $\Sigma=p_2^{-1}(F)$, and let $E_F$ be the manifold obtained by cutting $E_K$ open along $F$.
Choose the positive meridian $\mu$ to meet $F$ transversely in one point. Its class generates $H_1(E_K;\ZZ)$.
Hence the mod~$2$ intersection number of a closed curve with $F$ is given by $\varphi\bmod 2$.
Since $\mu$ crosses $F$ just once, $F$ does not separate $E_K$, so $E_F$ is connected.
The part of $\partial E_F$ created by the cut is the unit normal bundle of $F$.
We therefore obtain $E_2$ by gluing each point $(x,\nu)$ of this bundle in one copy of $E_F$ to $(x,-\nu)$ in the other.
The unit normal vector $\nu$ and the orientation of $E_K$ determine a local orientation of $F$ at $x$.
Thus $p_2|_\Sigma\colon\Sigma\to F$ is the orientation double cover.
We identify $E_F$ with one of the two copies and set $A=E_F\cap\partial E_2$.
Then $A$ is an annulus, and
\[
 \begin{aligned}
 E_2&=E_F\cup\iota(E_F),& E_F\cap\iota(E_F)&=\Sigma,\\
 \partial E_2&=A\cup\iota(A),& A\cap\iota(A)&=\partial\Sigma,\\
 \partial E_F&=\Sigma\cup A,& \Sigma\cap A&=\partial\Sigma=\partial A.
 \end{aligned}
\]
We give $\Sigma$ the orientation opposite to the boundary orientation induced by $E_F$.
The restriction $\iota|_\Sigma\colon\Sigma\to\Sigma$ reverses orientation.

For $\omega\in S^1\setminus\{1,-1\}$, consider the character
\[
 \rho_\omega\colon\pi_1(E_K)\longrightarrow U(1),\qquad g\longmapsto\omega^{\varphi(g)}.
\]
We write $\CC_\omega$ for the local system it defines and for its pullbacks.

Consider the left action of $\pi_1(E_K)$ on the universal cover $\widetilde E_K\to E_K$.
Fix a lift $\widetilde{*}$ of the basepoint.
Our convention is that a loop representing $g$ lifts to a path from $\widetilde{*}$ to $g\widetilde{*}$.
Write $g_*\colon C_*(\widetilde E_K;\ZZ)\to C_*(\widetilde E_K;\ZZ)$ for the chain map induced by $g$.
Taking coinvariants under the diagonal action of $\Gamma$ gives
\[
 C_*(E_2;\CC_\omega)=\bigl(\CC\otimes_\ZZ C_*(\widetilde E_K;\ZZ)\bigr)_\Gamma,\qquad
 [\rho_\omega(g)v\otimes g_*c]=[v\otimes c]\quad(g\in\Gamma).
\]
Equivalently, the right action on the coefficients is $v\cdot g=\omega^{-\varphi(g)}v$.
The nontrivial element $\mu\Gamma$ of $\pi_1(E_K)/\Gamma$ acts by
\[
 \tau_\omega\colon C_*(E_2;\CC_\omega)\longrightarrow C_*(E_2;\CC_\omega),
 \qquad [v\otimes c]\longmapsto[\omega v\otimes\mu_*c].
\]
Since $\mu^2\in\Gamma$, we have
$\tau_\omega^2[v\otimes c]=[\omega^2v\otimes(\mu^2)_*c]=[v\otimes c]$.

For $Y_0\subset Y\subset E_2$, the map $\tau_\omega$ sends chains in $Y$ to chains in $\iota(Y)$ and thus induces a~map
\[
 \tau_\omega\colon H_*(Y,Y_0;\CC_\omega)
 \longrightarrow H_*(\iota(Y),\iota(Y_0);\CC_\omega)
\]
that commutes with the maps induced by inclusions.
We write $\tau=\tau_\omega$ for short.

\begin{definition}\label{def:form}
Denote the inclusions of $\Sigma$ into the two copies of $E_F$ by
\[
 j\colon\Sigma\hookrightarrow E_F,\qquad
 j'\colon\Sigma\hookrightarrow\iota(E_F).
\]
We define the intersection pairing $I_\Sigma\colon H_1(\Sigma;\CC_\omega)\times H_1(\Sigma;\CC_\omega)\to\CC$ using $(v,w)\mapsto\bar v w$ on local coefficients.
Thus $I_\Sigma$ is conjugate-linear in the first variable. Define
\[
 \begin{aligned}
 L_F&=\ker\bigl[j_*\colon H_1(\Sigma;\CC_\omega)\longrightarrow H_1(E_F;\CC_\omega)\bigr],\\
 h_F(\omega)&\colon L_F\times L_F\longrightarrow\CC,\qquad
 (x,y)\longmapsto I_\Sigma(x,\tau y).
 \end{aligned}
\]
\end{definition}

The identities $j'_*\tau=\tau j_*$ and $\tau^2=\mathrm{Id}$ imply that
\[
 \tau(L_F)=\ker\bigl[j'_*\colon H_1(\Sigma;\CC_\omega)\longrightarrow H_1(\iota(E_F);\CC_\omega)\bigr].
\]
Since the local system is unitary and $\iota$ reverses the orientation of $\Sigma$, we have $I_\Sigma(\tau x,\tau y)=-I_\Sigma(x,y)$.
The skew-Hermitian symmetry of $I_\Sigma$ now gives
\[
 \overline{h_F(\omega)(y,x)}
 =-I_\Sigma(\tau x,y)=I_\Sigma(x,\tau y)=h_F(\omega)(x,y).
\]
Thus $h_F(\omega)$ is Hermitian.
Choosing $\iota(E_F)$ in place of $E_F$ replaces $L_F$ by $\ker j'_*$ and reverses the orientation of $\Sigma$.
Since $I_\Sigma(\tau x,\tau y)=-I_\Sigma(x,y)$, the map $\tau\colon L_F\to\ker j'_*$ is an isometric isomorphism between the forms arising from the two choices.
The equality $\rho_{-\omega}|_\Gamma=\rho_\omega|_\Gamma$ allows us to identify the two local systems on $E_2$.
Under this identification, $L_F$ is unchanged, and $\tau_{-\omega}=-\tau_\omega$ gives $h_F(-\omega)=-h_F(\omega)$.

\Needspace{7\baselineskip}
\subsection{\texorpdfstring{Rank estimates for $h_F$}{Rank estimates for h\_F}}
We show that if $F$ is nonorientable, then the rank of $h_F(\omega)$ is at most $b_1(F)-1$ (Proposition~\ref{prop:dim}).
We first compare the rank of $h_F(\omega)$ with that of $I_\Sigma$.

\begin{lemma}\label{lem:lag}
The subspace $L_F$ is isotropic with respect to $I_\Sigma$, and
\begin{equation}\label{eq:half}
 2\operatorname{rank}h_F(\omega)
 =\operatorname{rank}\bigl(I_\Sigma|_{L_F+\tau(L_F)}\bigr)
 \le \operatorname{rank}I_\Sigma .
\end{equation}
\end{lemma}
\begin{proof}
Let $x,y\in L_F$.
By the exact sequence of the pair $(E_F,\Sigma)$, we can choose $\xi\in H_2(E_F,\Sigma;\CC_\omega)$ such that $\partial\xi=y$.
Denote the intersection pairing of the triad $(E_F,\Sigma,A)$ by
\[
 I_{E_F}\colon H_1(E_F,A;\CC_\omega)\times H_2(E_F,\Sigma;\CC_\omega)\longrightarrow\CC.
\]
Let $\operatorname{rel}$ be the natural map from absolute to relative homology for the pair $(E_F,A)$.
Let $\eta\in H^1(E_F,A;\CC_\omega)$ be Poincar\'e dual to $\xi$.
By the boundary formula for the cap product~\cite[Lemma~A.13 and Theorem~A.15, p.~130]{FNOP}, the restriction of $\eta$ to $(\Sigma,\partial\Sigma)$ is dual to $\partial\xi$ up to sign.
Since $j_*x=0$, we obtain
\[
 I_\Sigma(x,y)=I_\Sigma(x,\partial\xi)
 =\pm I_{E_F}(\operatorname{rel}(j_*x),\xi)=0 .
\]

Next, pull back $I_\Sigma|_{L_F+\tau(L_F)}$ along the surjection
\[
 L_F\oplus L_F\longrightarrow L_F+\tau(L_F),\qquad (x,y)\longmapsto x+\tau y.
\]
Let $G$ be the matrix of $h_F(\omega)$ with respect to a basis of $L_F$.
Since $L_F$ and $\tau(L_F)$ are isotropic and $I_\Sigma(\tau x,y)=-I_\Sigma(x,\tau y)$, the pullback has matrix $\left(\begin{smallmatrix}0&G\\-G&0\end{smallmatrix}\right)$.
Pullback along a surjection preserves rank, which gives~\eqref{eq:half}.
\end{proof}

\Needspace{7\baselineskip}
\begin{proposition}\label{prop:dim}
Let $F$ be a connected nonorientable spanning surface with boundary slope $2m$. Then
\[
 |\sgn h_F(\omega)|\le\operatorname{rank}h_F(\omega)\le b_1(F)-1 .
\]
If, in addition, $H_1(E_2;\CC_\omega)=0$, then
\[
 \operatorname{rank}h_F(\omega)=
 \begin{cases}
 b_1(F)-1&\omega^{2m}\ne1,\\
 b_1(F)-2&\omega^{2m}=1 .
 \end{cases}
\]
\end{proposition}
\begin{proof}
Since $F$ is nonorientable, $\Sigma$ is connected and $\partial\Sigma$ consists of two circles.
For the pair $(\Sigma,\partial\Sigma)$ we have the exact sequence
\[
 H_1(\Sigma;\CC_\omega)\xrightarrow{\operatorname{rel}}
 H_1(\Sigma,\partial\Sigma;\CC_\omega)\longrightarrow
 H_0(\partial\Sigma;\CC_\omega)\longrightarrow H_0(\Sigma;\CC_\omega)\longrightarrow 0.
\]
By Poincar\'e--Lefschetz duality, the intersection pairing
\[
 H_1(\Sigma;\CC_\omega)\times H_1(\Sigma,\partial\Sigma;\CC_\omega)\longrightarrow\CC
\]
is perfect.
Precomposing it with $\operatorname{rel}$ in the second variable gives $I_\Sigma$.
Hence $\operatorname{rank}I_\Sigma=\operatorname{rank}\operatorname{rel}$.
Since the first two groups in the displayed exact sequence have the same dimension, we obtain
\begin{equation}\label{eq:half-dim}
 \begin{aligned}
 \operatorname{rank}I_\Sigma
 &=\dim H_1(\Sigma;\CC_\omega)-\dim H_0(\partial\Sigma;\CC_\omega)+\dim H_0(\Sigma;\CC_\omega)\\
 &=2b_1(F)-2+2\dim H_0(\Sigma;\CC_\omega)-\dim H_0(\partial\Sigma;\CC_\omega).
 \end{aligned}
\end{equation}
The second equality uses $\chi(\Sigma)=2\chi(F)$ and $H_2(\Sigma;\CC_\omega)=0$.
For each boundary circle $C$, the inclusion $C\hookrightarrow\Sigma$ induces a surjection $H_0(C;\CC_\omega)\to H_0(\Sigma;\CC_\omega)$.
Since $p_2|_C\colon C\to\partial F$ is a homeomorphism and $\varphi(\partial F)=2m$, the character on $C$ is trivial if and only if $\omega^{2m}=1$.
Thus
\[
 \dim H_0(\Sigma;\CC_\omega)\le\tfrac12\dim H_0(\partial\Sigma;\CC_\omega)
 =\begin{cases}0&\omega^{2m}\ne1,\\1&\omega^{2m}=1.\end{cases}
\]
Combining this with~\eqref{eq:half} and~\eqref{eq:half-dim} gives the upper bound.

Now suppose that $H_1(E_2;\CC_\omega)=0$.
Since $\mu^2\in\Gamma$ and $\rho_\omega(\mu^2)=\omega^2\ne1$, we have $H_0(E_2;\CC_\omega)=0$.
The Mayer--Vietoris sequence for $E_2=E_F\cup\iota(E_F)$ gives
\begin{align}
 H_1(\Sigma;\CC_\omega)&\xrightarrow{(j_*,-j'_*)}
 H_1(E_F;\CC_\omega)\oplus H_1(\iota(E_F);\CC_\omega)\longrightarrow 0,\label{eq:mv-rank-one}\\
 H_0(\Sigma;\CC_\omega)&\xrightarrow{\ \cong\ }
 H_0(E_F;\CC_\omega)\oplus H_0(\iota(E_F);\CC_\omega).\label{eq:mv-rank-zero}
\end{align}
Given $x\in H_1(\Sigma;\CC_\omega)$, choose a preimage $y$ of $(j_*x,0)$ under the first map in~\eqref{eq:mv-rank-one}.
Then $y\in\ker j'_*=\tau(L_F)$ and $x-y\in L_F$.
Thus $L_F+\tau(L_F)=H_1(\Sigma;\CC_\omega)$, and equality holds in~\eqref{eq:half}.

The map $\tau$ is an isomorphism between the two summands on the right of~\eqref{eq:mv-rank-zero}.
Since $\Sigma$ is connected and the local system has rank $1$, we have
\[
 2\dim H_0(E_F;\CC_\omega)=\dim H_0(\Sigma;\CC_\omega)\le 1 .
\]
It follows that $H_0(\Sigma;\CC_\omega)=0$, so~\eqref{eq:half} and~\eqref{eq:half-dim} give
\[
 \operatorname{rank}h_F(\omega)=\tfrac12\operatorname{rank}I_\Sigma
 = b_1(F)-1-\tfrac12\dim H_0(\partial\Sigma;\CC_\omega).
\]
Substituting the values of $\tfrac12\dim H_0(\partial\Sigma;\CC_\omega)$ computed above completes the proof.
\end{proof}

\Needspace{6\baselineskip}
Let $\Delta_K$ denote the Alexander polynomial of $K$.
We now express the vanishing condition in Proposition~\ref{prop:dim} in terms of $\Delta_K$.
In the chain complex $C_*(E_2;\CC_\omega)$ of Section~\ref{sec:cut}, imposing the relation $\tau_\omega=\pm\mathrm{Id}$ gives $[v\otimes\mu_*c]=[\pm\bar\omega v\otimes c]$.
The resulting quotient is $C_*(E_K;\CC_{\pm\omega})$.
For each sign, the projection $(\mathrm{Id}\pm\tau_\omega)/2$ identifies this quotient with the subcomplex $\ker(\tau_\omega\mp\mathrm{Id})$.
Since $\tau_\omega^2=\mathrm{Id}$, we obtain
\[
 H_1(E_2;\CC_\omega)\cong H_1(E_K;\CC_\omega)\oplus H_1(E_K;\CC_{-\omega}).
\]
With the right action of Section~\ref{sec:cut}, $\mu$ acts on the two coefficient systems by $\bar\omega$ and $-\bar\omega$, respectively.
We apply Conway's description of the nullity~\cite[Proposition~2(2), (7)]{Conway} at $\bar\omega$ and $-\bar\omega$.
Since $\Delta_K$ has integer coefficients, its set of zeros is invariant under complex conjugation. Thus
\[
 H_1(E_2;\CC_\omega)=0\quad\Longleftrightarrow\quad
 \Delta_K(\omega)\Delta_K(-\omega)\ne0 .
\]

\Needspace{7\baselineskip}
\section[Antipodal Levine--Tristram signatures and boundary slopes]{Antipodal Levine--Tristram signatures\\and boundary slopes}\label{sec:signature}
In Theorem~\ref{thm:bound} we express $\sgn h_F(\omega)$ in terms of the boundary slope and the difference between the Levine--Tristram signatures at antipodal points.
Combining this formula with the rank bound in Proposition~\ref{prop:dim} gives the inequality in~\eqref{eq:intro-ant} (Corollary~\ref{cor:flow-bound}).

Throughout this section, we write $\omega=e^{\sqrt{-1}\theta}$ with $\theta\in\mathbb R$. Let $V$ be a Seifert matrix for a knot $K$. The Levine--Tristram signature of $K$ at $\omega$ (see~\cite[\S 2.1]{Conway}) is
\[
 \sigma_K(\theta)=\sgn V_\omega,\qquad
 V_\omega=(1-\omega)V+(1-\bar\omega)V^{\mathsf T}.
\]
We use this definition even when $V_\omega$ is singular.
The function $\sigma_K$ is even and $2\pi$-periodic. We have $\sigma_K(0)=0$, and $\sigma_K(\pi)$ is the ordinary knot signature.
With this convention, the right-handed trefoil has $\sigma_{T(2,3)}(\pi)=-2$. We denote the difference between the signatures at antipodal points by $\sigma_K^{\mathrm{ant}}(\theta):=\sigma_K(\theta)-\sigma_K(\theta+\pi)$. By evenness and periodicity, this difference also equals $\sigma_K(\theta)-\sigma_K(\pi-\theta)$. Unless otherwise stated, we assume $0<\theta<\pi$ in this section.

\begin{theorem}\label{thm:bound}
Let $F$ be a connected surface that spans a knot $K$ and has boundary slope $2m$. For every \mbox{$\theta\in(0,\pi)$},
\begin{equation}\label{eq:flow-formula}
 \sigma_K^{\mathrm{ant}}(\theta)-\sgn h_F(e^{\sqrt{-1}\theta})
 =m-\left\lfloor\frac{m\theta}{\pi}\right\rfloor
   -\left\lceil\frac{m\theta}{\pi}\right\rceil=:\kappa_m(\theta).
\end{equation}
\end{theorem}

The proof uses two properties of $\sgn h_F(\omega)$.
In Section~\ref{subsec:sum} we prove additivity under boundary connected sum when at least one summand is a Seifert surface (Proposition~\ref{prop:flow-add}).
In Section~\ref{subsec:slope} we show that if two surfaces span the same knot and have the same boundary slope, then their Hermitian forms have the same signature (Proposition~\ref{prop:same-slope}).
In Section~\ref{subsec:antipodal} we use these properties to write $\sgn h_F(\omega)$ as the sum of the signatures associated with a Seifert surface for $K$ and a surface spanning the unknot (Proposition~\ref{prop:split}).
We compute these signatures in Propositions~\ref{prop:seifert} and~\ref{prop:unknot}, respectively.

\subsection{\texorpdfstring{Boundary connected sums and additivity of $\sgn h_F$}{Boundary connected sums and additivity of sign h\_F}}\label{subsec:sum}
Under boundary connected sum, the first Betti number and the boundary slope are additive.
The signature of the resulting Hermitian form differs from the sum of the two signatures by at most $1$.
We use this bound in Appendix~\ref{sec:unknot}.
When at least one summand is a Seifert surface, the signature is additive. We use this fact in Section~\ref{subsec:antipodal}.

\begin{proposition}\label{prop:flow-add}
Let $F=F_1\natural F_2$ be the boundary connected sum of two connected spanning surfaces $F_1,F_2$. Then
\begin{equation}\label{eq:add-error}
 \bigl|\sgn h_F(\omega)-\sgn h_{F_1}(\omega)-\sgn h_{F_2}(\omega)\bigr|\le 1 .
\end{equation}
If at least one of the two surfaces is a Seifert surface, then $h_F(\omega)\cong h_{F_1}(\omega)\oplus h_{F_2}(\omega)$ as Hermitian forms. In particular, the signature is additive in this case.
\end{proposition}
\begin{proof}
We first bound the codimension of $L_{F_1}\oplus L_{F_2}$ in $L_F$.
We then compare signatures by restricting $h_F(\omega)$ to this subspace.

Let $K_i=\partial F_i$ and $K=K_1\#K_2$. The decomposing annulus for the connected sum meets $F$ in a single arc. Cutting the annulus along this arc gives a disk $D$. Writing $\Sigma_i$ for the orientation double cover of $F_i$, we have
\[
 E_F=E_{F_1}\cup_D E_{F_2},\qquad
 \Sigma=\Sigma_1\cup_C\Sigma_2,\qquad C=D\cap\Sigma,
\]
where $C$ consists of the two arcs resulting from the cut. For each $E_{F_i}$, we choose the copy contained in $E_F$.
Take the core of the decomposing annulus as a common positive meridian. Then the inclusions $E_{K_i}\hookrightarrow E_K$ preserve the linking number homomorphisms.
Choose compatible lifts of the basepoint. On each $\Sigma_i$, the local system $\CC_\omega$ and the chain map $\tau$ then agree with those defined using $K_i$.

Consider the inclusions $j_i\colon\Sigma_i\hookrightarrow E_{F_i}$, $j\colon\Sigma\hookrightarrow E_F$, and $k\colon C\hookrightarrow D$.
Since $H_1(C;\CC_\omega)=H_1(D;\CC_\omega)=0$, naturality gives the following commutative diagram, whose rows are portions of the Mayer--Vietoris exact sequences.
\[
 \setlength{\arraycolsep}{3pt}
 \begin{array}{@{}ccccccc@{}}
 0&\longrightarrow&H_1(\Sigma_1;\CC_\omega)\oplus H_1(\Sigma_2;\CC_\omega)
 &\longrightarrow&H_1(\Sigma;\CC_\omega)&\xrightarrow{\delta_\Sigma}&H_0(C;\CC_\omega)\\[2pt]
 &&\big\downarrow\rlap{$\scriptstyle\,j_{1*}\oplus j_{2*}$}
 &&\big\downarrow\rlap{$\scriptstyle\,j_*$}
 &&\big\downarrow\rlap{$\scriptstyle\,k_*$}\\[2pt]
 0&\longrightarrow&H_1(E_{F_1};\CC_\omega)\oplus H_1(E_{F_2};\CC_\omega)
 &\longrightarrow&H_1(E_F;\CC_\omega)&\xrightarrow{\delta_E}&H_0(D;\CC_\omega)
 \end{array}
\]
Identify the direct sum in the top row with its image.
The diagram commutes, and the map from the direct sum in the bottom row is injective. Hence
\[
 \ker(\delta_\Sigma|_{L_F})=L_{F_1}\oplus L_{F_2},\qquad
 \delta_\Sigma(L_F)\subset\ker k_* .
\]
After we trivialize the local system over $D$, the map $k_*$ is given by $k_*(u,v)=u+v$.
Thus $L_{F_1}\oplus L_{F_2}$ has codimension at most $1$ in $L_F$.

If $F_1$ is a Seifert surface, the two arcs of $C$ lie in distinct components of $\Sigma_1$, and the local system is trivial on each component.
Thus $H_0(C;\CC_\omega)\to H_0(\Sigma_1;\CC_\omega)$ is an isomorphism.
The map following $\delta_\Sigma$ in the Mayer--Vietoris sequence is therefore injective.
By exactness, $\delta_\Sigma=0$, so $L_F=L_{F_1}\oplus L_{F_2}$.

For arbitrary $F_1$ and $F_2$, the map $\iota$ preserves each $\Sigma_i$, so we can compute intersections in the interiors of $\Sigma_1$ and $\Sigma_2$. Thus
\[
 h_F(\omega)|_{L_{F_1}\oplus L_{F_2}}=h_{F_1}(\omega)\oplus h_{F_2}(\omega).
\]
Since $L_{F_1}\oplus L_{F_2}$ has codimension at most $1$ in $L_F$, this restriction decreases each of the positive and negative indices of inertia by at most $1$. This proves~\eqref{eq:add-error}.
\end{proof}

\subsection{\texorpdfstring{The knot and the boundary slope determine $\sgn h_F$}{The knot and the boundary slope determine sign h\_F}}\label{subsec:slope}
Livingston~\cite[Theorem~1]{Livingston2026} showed that the knot and the boundary slope determine the rational Witt class of the Gordon--Litherland form $G_F$. The next proposition shows that they also determine $\sgn h_F(\omega)$ for each $\omega$.

\begin{proposition}\label{prop:same-slope}
Let $F_0,F_1$ be connected spanning surfaces for the same knot $K$. If they have the same boundary slope, then
\[
 \sgn h_{F_0}(\omega)=\sgn h_{F_1}(\omega).
\]
\end{proposition}
\begin{proof}
Since the boundary slopes agree, we can choose the same parallel of $K$ for $F_0$ and $F_1$.
Thus the half-twisted bands at the start of Gordon and Litherland's argument~\cite[Theorem~11, Proof~II, pp.~66--67]{GL} are unnecessary.
As in step~(4) of that proof, choose a regular level of the cobordism from $F_0$ to $F_1$ after all the $1$-handles have been attached but before any $2$-handles are attached.
Viewed from either end of the cobordism, the surface at this level is obtained from the corresponding $F_i$ by adding tubes and applying an ambient isotopy.
The ambient isotopy preserves linking numbers, and its lift to $E_2$ starting at the identity commutes with $\iota$.
Thus the induced maps on homology with local coefficients commute with $\tau$ and preserve the intersection pairing.
The result therefore follows from Lemma~\ref{lem:tube} below.
\end{proof}

Suppose that $D^2\times[0,1]$ is embedded in $\operatorname{int}E_K$ so that
\[
 D^2\times\{0,1\}\subset\operatorname{int}F,\qquad
 (D^2\times(0,1))\cap F=\varnothing.
\]
By \emph{adding a tube} to $F$ we mean
removing the interiors of the two end disks from $F$ and attaching the annulus $\partial D^2\times[0,1]$ along the resulting boundary circles.
We work with the surface before rounding the corners.

\begin{lemma}\label{lem:tube}
Let $F'$ be the spanning surface obtained by adding a single tube to $F$. Then
\[
 \sgn h_{F'}(\omega)=\sgn h_F(\omega).
\]
\end{lemma}
\begin{proof}
The annulus added to $F$ lifts to two annuli in $E_2$.
We will compare $h_F(\omega)$ with the restriction of $h_{F'}(\omega)$ to the orthogonal complement of the class $c$ represented by the core of one of these annuli.

Denote the two lifts of $D^2\times[0,1]$ to $E_2$ by $W\subset E_F$ and $\iota(W)\subset\iota(E_F)$. Write
\[
 D_s=D^2\times\{s\}\quad(s=0,1),\qquad B=\partial D^2\times[0,1]
\]
for the end disks and the lateral annulus of $W$, respectively. Set $\Sigma'=p_2^{-1}(F')$, $P=\Sigma\cap\Sigma'$, and $X=\overline{E_F\setminus W}$.
Cutting $E_2$ along $\Sigma'$ separates $X$ from $W$ at $B$, but $X$ remains attached to $\iota(W)$ along $\iota(D_0\sqcup D_1)$. Choosing the side containing $X$ as $E_{F'}$, we obtain
\[
 \begin{array}{ll}
 E_F=X\cup_B W, & \Sigma=P\cup D_0\cup D_1\cup\iota(D_0)\cup\iota(D_1),\\
 E_{F'}=X\cup_{\iota(D_0\sqcup D_1)}\iota(W), & \Sigma'=P\cup B\cup\iota(B).
 \end{array}
\]
We have $\iota(P)=P$, and the orientations of $\Sigma$ and $\Sigma'$ agree on $P$.

Since $W$ and $\iota(W)$ are contractible, the local system is trivial on each.
Choose trivializations that correspond under $\tau$.
The two lifts of the annulus added to $F$ are $B$ and $\iota(B)$. The core of $\iota(B)$ is
\[
 \gamma=\iota(\partial D^2\times\{1/2\})=\partial\iota(D^2\times\{1/2\}).
\]
This curve bounds a disk in $\iota(W)\subset E_{F'}$, so $c=[\gamma]\in L_{F'}$.
The core of $B$ represents $\tau c$. Since the two cores are disjoint, $h_{F'}(\omega)(c,c)=I_{\Sigma'}(c,\tau c)=0$.

We now pull back $h_F(\omega)$ and the restricted form to a common vector space.

\Needspace{7\baselineskip}
The inclusions induce the following commutative diagram, where $j_X\colon P\hookrightarrow X$.
\[
 \setlength{\arraycolsep}{2.6pt}
 \begin{array}{@{}ccccc@{}}
 H_1(\Sigma;\CC_\omega)&\xleftarrow{\,i_*\,}&H_1(P;\CC_\omega)&\xrightarrow{\,i'_*\,}&H_1(\Sigma';\CC_\omega)\\
 \big\downarrow&&\big\downarrow\rlap{$\scriptstyle\,j_{X*}$}&&\big\downarrow\\
 H_1(E_F;\CC_\omega)&\xleftarrow{\,k_*\,}&H_1(X;\CC_\omega)&\xrightarrow{\,k'_*\,}&H_1(E_{F'};\CC_\omega)
 \end{array}
\]
Set $L_X=\ker j_{X*}$. The kernels of the left and right vertical maps are $L_F$ and $L_{F'}$, respectively. We will show that
\begin{equation}\label{eq:tube-images}
 i_*(L_X)=L_F,\qquad i'_*(L_X)=\langle c\rangle^{\perp_{h_{F'}(\omega)}}.
\end{equation}

By excision,
\[
 \begin{aligned}
 H_2(E_F,X;\CC_\omega)&\cong H_2(W,B;\CC)=\langle[D_0]\rangle,\\
 H_2(E_{F'},X;\CC_\omega)&\cong H_2\bigl(\iota(W),\iota(D_0\sqcup D_1);\CC\bigr)=0 .
 \end{aligned}
\]
The long exact sequences of the pairs therefore give $\ker k_*=\langle j_{X*}[\partial D_0]\rangle$ and show that $k'_*$ is injective.
We obtain $\Sigma$ from $P$ by attaching four disks, so $i_*$ is surjective and $i_*[\partial D_0]=0$.
Lift $x\in L_F$ to $a\in H_1(P;\CC_\omega)$.
By the left square, $j_{X*}a\in\ker k_*$.
Subtracting a suitable multiple of $[\partial D_0]$ from $a$ gives an element of $L_X$ that still maps to $x$ under $i_*$.
The reverse inclusion also follows from the left square, so $i_*(L_X)=L_F$.

For any $a\in H_1(P;\CC_\omega)$, the right square and the injectivity of $k'_*$ give $i'_*a\in L_{F'}\iff a\in L_X$. Hence
\[
 i'_*(L_X)=L_{F'}\cap\im i'_* .
\]
By excision, $H_1(\Sigma',P;\CC_\omega)$ has a basis represented by two arcs crossing the annuli $\iota(B)$ and $B$, respectively.
Orient the cores and choose their coefficients so that they represent $c$ and $\tau c$, respectively, in $\Sigma'$.
In each annulus, choose the orientation and coefficient of the crossing arc so that the intersection number of the core with the arc, in that order, is $1$.
In this basis, the relevant part of the long exact sequence of the pair is
\[
 \begin{gathered}
 H_1(P;\CC_\omega)\xrightarrow{i'_*} H_1(\Sigma';\CC_\omega)
 \xrightarrow{\operatorname{rel}}H_1(\Sigma',P;\CC_\omega)\cong\CC^2,\\
 \operatorname{rel}(x)=\bigl(I_{\Sigma'}(c,x),I_{\Sigma'}(\tau c,x)\bigr).
 \end{gathered}
\]
For $x\in L_{F'}$, the first component vanishes by isotropy (Lemma~\ref{lem:lag}). The second is $I_{\Sigma'}(\tau c,x)=-I_{\Sigma'}(c,\tau x)=-h_{F'}(\omega)(c,x)$. Thus $L_{F'}\cap\ker\operatorname{rel}=\langle c\rangle^{\perp_{h_{F'}(\omega)}}$, which proves the second equality in~\eqref{eq:tube-images}.

\Needspace{7\baselineskip}
For $a,b\in L_X$, computing intersections in the interior of $P$ gives
\[
 h_F(\omega)(i_*a,i_*b)=h_{F'}(\omega)(i'_*a,i'_*b).
\]
Pullback along a surjection preserves signature, so~\eqref{eq:tube-images} gives the first equality in
\[
 \sgn h_F(\omega)=\sgn\bigl(h_{F'}(\omega)|_{\langle c\rangle^{\perp_{h_{F'}(\omega)}}}\bigr)=\sgn h_{F'}(\omega).
\]
For the second equality, suppose first that $c$ lies in the radical of $h_{F'}(\omega)$.
Then the orthogonal complement of $c$ is all of $L_{F'}$.
Otherwise, the isotropic vector $c$ lies in a hyperbolic plane that splits off as an orthogonal summand.
Restricting to the orthogonal complement of $c$ then decreases the positive and negative indices of inertia by one each.
\end{proof}

\Needspace{7\baselineskip}
\subsection{\texorpdfstring{Computing $\sgn h_S$ from a Seifert matrix}{Computing sign h\_S from a Seifert matrix}}\label{subsec:seifert}
For a Seifert surface $S$, we can express the homomorphism $j_*$ induced by inclusion in terms of a Seifert matrix, as in Friedl and Powell~\cite[proof of Theorem~4.1]{FP}.
We use this description and the matrix of the intersection pairing $I_\Sigma$ to compute $\sgn h_S(\omega)$.

\begin{proposition}\label{prop:seifert}
Let $S$ be a Seifert surface for a knot $K$. Then
\[
 \sgn h_S(\omega)=\sigma_K(\theta)-\sigma_K(\theta+\pi).
\]
\end{proposition}
\begin{proof}
Orient $S$ so that $\partial S=K$.
Let $S^-$ and $S^+$ denote the copies of $S$ on the negative and positive sides of the cut, respectively.
Choose oriented simple closed curves $c_1,\ldots,c_n$ representing a basis of $H_1(S;\ZZ)$.
Denote their push-offs to $S^\pm$ by $c_i^\pm$ and set
\[
 V=\bigl(\operatorname{lk}(c_i,c_j^+)\bigr)_{ij},\qquad J=V-V^{\mathsf T}.
\]
Every loop in $E_S$ can be pushed into $\operatorname{int} E_S$, where it is disjoint from $S$ and hence has linking number zero with $K$.
Thus $\varphi$ vanishes on $\pi_1(E_S)$. Fix a lift of $E_S$ to the infinite cyclic cover of $E_K$ and use it to trivialize the local system on $E_S$.
On $\Sigma=S^-\sqcup S^+$, use the bases given by the $c_i^-$ and the $c_i^+$, in that order.
In $H_1(E_S;\ZZ)$, choose the basis dual to $c_1,\ldots,c_n$ under the linking pairing.
In these bases, the homomorphism induced by inclusion is given by
\[
 j_*\colon\CC^n\oplus\CC^n\longrightarrow\CC^n,\qquad
 (x,y)\longmapsto V^{\mathsf T}x+Vy,\qquad L_S=\ker j_* .
\]
In a product neighborhood of $S$ in $S^3$, let $A_i$ be the annulus between the two push-offs of $c_i$, oriented so that $\partial A_i=c_i^+-c_i^-$.
Computing the algebraic intersection of $A_i$ with $c_j$ gives
$I_S(c_i,c_j)=\operatorname{lk}(c_i^+,c_j)-\operatorname{lk}(c_i^-,c_j)=-J_{ij}$.
On $S^-$ the orientation of $\Sigma$ is opposite to that of $S$, and on $S^+$ it agrees with that of $S$.
Cutting a positive meridian along $S$ gives an arc running from the positive side to the negative side.
Thus the two sides of the chosen lift satisfy $\widetilde S^-=t\widetilde S^+$, where $t$ is the positive deck transformation.
With the conventions of Section~\ref{sec:cut}, $\tau$ therefore sends a coefficient $y$ on $S^+$ to $\omega y$ on $S^-$.
Together with $\tau^2=\mathrm{Id}$, these observations give
\[
 I_\Sigma=\begin{pmatrix}J&0\\0&-J\end{pmatrix},\qquad
 \tau(x,y)=(\omega y,\bar\omega x).
\]

The unitary transformation $Q(x,y)=\tfrac1{\sqrt2}(x-\omega y,x+\omega y)$ diagonalizes $\tau$. Writing $\dagger$ for the conjugate transpose, we have $Q\tau Q^\dagger=(-\mathrm{Id})\oplus\mathrm{Id}$.
Since $\sigma_K$ is even, the signatures of $V_{\bar\omega}$ and $V_{-\bar\omega}$ are $\sigma_K(\theta)$ and $\sigma_K(\theta+\pi)$, respectively. Set $P_\omega(x,y)=\bar\omega x+\omega y$. Since $j_*=(V^{\mathsf T}\;\;V)$, we have
\begin{equation}\label{eq:seifert-congruence}
 G:=Q^\dagger(V_{\bar\omega}\oplus(-V_{-\bar\omega}))Q
 =I_\Sigma\tau-(j_*)^\dagger P_\omega-P_\omega^\dagger j_* .
\end{equation}
When we restrict both variables to $L_S=\ker j_*$, the last two terms vanish, so $G|_{L_S}=h_S(\omega)$.
Define $U\colon\CC^n\to\CC^n\oplus\CC^n$ by $Uu=(u,-u)$. Then $j_*U=-J$, and
\[
 GU=(\omega-\bar\omega)(j_*)^\dagger,\qquad U^\dagger GU=(\omega-\bar\omega)J .
\]
Because $\omega\ne\bar\omega$, the identity for $GU$ gives $(\im U)^{\perp_G}=L_S$.
Since $\partial S$ is connected, $J$ is invertible.
Hence the restriction of $G$ to $\im U$ is nondegenerate even when $G$ is singular.
This restriction has signature zero because $J$ is real and skew-symmetric.
The orthogonal decomposition $\CC^{2n}=\im U\oplus L_S$ now gives
\[
 \sgn h_S(\omega)=\sgn G
 =\sgn V_{\bar\omega}-\sgn V_{-\bar\omega}
 =\sigma_K(\theta)-\sigma_K(\theta+\pi).\qedhere
\]
\end{proof}

\Needspace{7\baselineskip}
\subsection{\texorpdfstring{A decomposition of $\sgn h_F$ and bounds on $\sigma_K^{\mathrm{ant}}$}{A decomposition of sign h\_F and bounds on σ\_K\textasciicircum ant}}\label{subsec:antipodal}
Let $S_K$ be a Seifert surface for $K$, and let $U_m$ be a connected surface that spans the unknot and has boundary slope $2m$.
Here we choose $U_m$ so that $b_1(U_m)=|m|$.
Take $U_0$ to be a disk. For $m\ne0$, take the boundary connected sum of $|m|$ standard M\"obius bands, each of boundary slope $\pm2$, with the sign chosen to agree with that of $m$.

\begin{proposition}\label{prop:split}
Let $F$ be a connected surface that spans a knot $K$ and has boundary slope $2m$. Then
\begin{equation}\label{eq:split-sign}
 \sgn h_F(\omega)=\sgn h_{S_K}(\omega)+\sgn h_{U_m}(\omega).
\end{equation}
\end{proposition}
\begin{proof}
The surface $S_K\natural U_m$ spans $K$ and has boundary slope $2m$. Thus Proposition~\ref{prop:same-slope} allows us to replace $F$ by $S_K\natural U_m$. The result follows by additivity (Proposition~\ref{prop:flow-add}).
\end{proof}

\begin{proof}[Proof of Theorem~\ref{thm:bound}]
By Proposition~\ref{prop:seifert}, the first term on the right of~\eqref{eq:split-sign} is $\sigma_K^{\mathrm{ant}}(\theta)$. By Proposition~\ref{prop:unknot}, the second is $-\kappa_m(\theta)$.
This proves~\eqref{eq:flow-formula}.
\end{proof}

\Needspace{7\baselineskip}
Let $\alpha$ be the even $2\pi$-periodic function given on $[0,\pi]$ by $\alpha(\theta)=1-2\theta/\pi$.
\begin{corollary}\label{cor:flow-bound}
Let $F$ be a connected nonorientable surface that spans a knot $K$ and has boundary slope $2m$. Set $b=b_1(F)$. For $0<\theta<\pi$, we have
\begin{align}
 \left|\sigma_K^{\mathrm{ant}}(\theta)-\kappa_m(\theta)\right|&\le b-1,\label{eq:rounded-slope}\\
 \left|\sigma_K^{\mathrm{ant}}(\theta)-m\alpha(\theta)\right|&<b.\label{eq:flow-bound}
\end{align}
\end{corollary}
\begin{proof}
Theorem~\ref{thm:bound} and Proposition~\ref{prop:dim} give the first inequality.
For the second, set \mbox{$x=m\theta/\pi$} and observe that
\[
 |\kappa_m(\theta)-m\alpha(\theta)|=|2x-\lfloor x\rfloor-\lceil x\rceil|<1.\qedhere
\]
\end{proof}
Taking a one-sided limit in~\eqref{eq:flow-bound} replaces $<$ by $\le$.
The function $\sigma_K$ vanishes near $0$.
Since $\Delta_K(-1)\ne0$, $\sigma_K$ is continuous at $\pi$~\cite[\S 2.1]{Conway}.
Thus letting $\theta\to\pi-0$ gives $|\sigma_K(\pi)+m|\le b$.
Both $\sigma_K^{\mathrm{ant}}$ and $\alpha$ change sign when we add $\pi$ to $\theta$.
It follows that
\begin{equation}\label{eq:circle}
 |\sigma_K^{\mathrm{ant}}(\theta)-m\alpha(\theta)|
 \begin{cases}
 < b &(\theta\notin\pi\ZZ),\\
 \le b &(\theta\in\pi\ZZ)
 \end{cases}
\end{equation}
for all $\theta\in\mathbb R$.

\Needspace{7\baselineskip}
\section[Linear combinations of Levine--Tristram signatures and boundary slopes]{Linear combinations of Levine--Tristram signatures\\and boundary slopes}\label{sec:linear}
Throughout this section, let $F$ be a connected nonorientable spanning surface for a knot $K$.
Write $b=b_1(F)$ and denote the boundary slope of $F$ by $2m$.

For coprime integers $p,r$ with $p>0$, let $K_{p,r}$ denote the $(p,r)$-cable of $K$. This cable represents $p[\lambda_0]+r[\mu]$ in $H_1(\partial E_K;\ZZ)$, so its winding number is $p$.
We use Litherland's satellite formula~\cite[Theorem~2]{Litherland} in the form proved by Toffoli~\cite[Theorem~4.2.10]{Toffoli} for all points of the unit circle.
For cables, this gives
\[
 \sigma_{K_{p,r}}(\theta)=\sigma_{T(p,r)}(\theta)+\sigma_K(p\theta)
 \qquad(\theta\in\mathbb R).
\]

\subsection{Linear combinations bounded in terms of the first Betti number and the boundary slope}\label{subsec:linear}
The function $\sigma_K$ is even and $2\pi$-periodic, and $\sigma_K(0)=0$.
Thus, in finite linear combinations of the values $\sigma_K(\theta)$, we may restrict $\theta$ to $(0,\pi]$.

\begin{theorem}\label{thm:linear}
Let $\beta\colon(0,\pi]\to\CC$ be a finitely supported function and set
\[
 f_\beta(K)=\sum_{0<\theta\le\pi}\beta(\theta)\sigma_K(\theta).
\]
The following conditions are equivalent.
\begin{enumerate}\setlength\itemsep{2pt}
 \item[(i)] For each positive integer $b$ and each integer $m$, there is a real number $C_{\beta,b,m}\ge0$ such~that
 \[
  |f_\beta(K)|\le C_{\beta,b,m}
 \]
 for every knot $K$ admitting a connected nonorientable spanning surface with first Betti number $b$ and boundary slope $2m$.
 \item[(ii)] For $0<\theta<\pi$, we have $\beta(\pi-\theta)=-\beta(\theta)$.
 \item[(iii)] There is a finitely supported function $a\colon(\pi/2,\pi]\to\CC$ such that for every knot $K$,
 \[
  f_\beta(K)=\sum_{\pi/2<\theta\le\pi}a(\theta)\sigma_K^{\mathrm{ant}}(\theta).
 \]
 \item[(iv)] There exist $\alpha_\beta\in\CC$ and $C_\beta\ge0$ such that for every pair $(K,F)$,
 \[
    |f_\beta(K)-m\alpha_\beta|\le C_\beta b .
 \]
\end{enumerate}
When these conditions hold, $\alpha_\beta$ in~(iv) is unique and does not depend on $C_\beta$.
\end{theorem}

\Needspace{7\baselineskip}
Cha and Livingston~\cite[Theorem~1]{CL} proved that the functions $K\mapsto\sigma_K(\theta)$ for $0<\theta<\pi$ are linearly independent.
We also need to treat the endpoint $\theta=\pi$.
The next lemma constructs knots with a specific pattern of signature values at finitely many points on the unit circle.
For the sharpness argument in Section~\ref{subsec:fourier}, we need the knots realizing the value $2g-2$ to bound Seifert surfaces of genus $g$.

\begin{lemma}\label{lem:halves}
Let $\Theta\subset\mathbb R$ be a finite set and choose $-1<t<1$ such that $\cos\theta\ne t$ for every $\theta\in\Theta$.
For each integer $g\ge2$, there is a knot $K_g$ that bounds a Seifert surface of genus $g$ and satisfies
\begin{equation}\label{eq:halfvalues}
 \sigma_{K_g}(\theta)=
 \begin{cases}
  2g-2 & (\cos\theta<t),\\
  0    & (\cos\theta>t)
 \end{cases}
 \qquad(\theta\in\Theta).
\end{equation}
\end{lemma}
\begin{proof}
For a positive integer $Q$, let $V_{12}$ be the $g\times g$ matrix with $1$ on the diagonal, $\lfloor Q\sqrt{2-2t}\rfloor$ on the superdiagonal, and $0$ elsewhere.
Set
\[
 D=\operatorname{diag}(-1,1,\ldots,1),\qquad
 V=\begin{pmatrix}Q\mathrm{Id}_g&V_{12}\\0&QD\end{pmatrix}.
\]
Since $\det(V-V^{\mathsf T})=(\det V_{12})^2=1$, there is a Seifert surface of genus $g$ with Seifert matrix $V$~\mbox{\cite[Corollary~5.1.6]{Kawauchi}}.
Let $K_g^{(Q)}$ be its boundary.

For $\theta\in\Theta$, set $\omega=e^{\sqrt{-1}\theta}$ and $s=|1-\omega|^2=2-2\cos\theta$.
If $s=0$, then $\sigma_{K_g^{(Q)}}(\theta)=0$ and $\cos\theta=1>t$.
Now suppose that $s>0$. The upper left block $s\mathrm{Id}_g$ of $Q^{-1}V_\omega$ is positive definite, and its Schur complement satisfies
\[
 sD-Q^{-2}V_{12}^{\mathsf T}V_{12}
 \xrightarrow{Q\to\infty}[-s]\oplus 2(t-\cos\theta)\mathrm{Id}_{g-1}.
\]
Indeed, the first column of $Q^{-1}V_{12}$ tends to zero, and the remaining columns converge to mutually orthogonal vectors of length $\sqrt{2-2t}$.
Since $\cos\theta\ne t$, the limiting Schur complement is nonsingular.
For sufficiently large $Q$, the Schur complement therefore has the same signature as its limit. Adding the contribution $g$ from the upper left block gives
\[
 \sigma_{K_g^{(Q)}}(\theta)=(g-1)\bigl(1+\operatorname{sgn}(t-\cos\theta)\bigr).
\]
The same formula holds for $s=0$ by the observation above.
Since $\Theta$ is finite, for each $g$ we can choose a single $Q$ for which this equality holds for every $\theta\in\Theta$.
Taking $K_g=K_g^{(Q)}$ gives~\eqref{eq:halfvalues}.
\end{proof}

\Needspace{7\baselineskip}
\begin{proof}[Proof of Theorem~\ref{thm:linear}]
We first prove that (i) implies (ii).
We need only a uniform bound on $f_\beta(K_{2,1})$ as $K$ varies.
For odd $r$, the cable $K_{2,r}$ bounds a standard M\"obius band with core $K$.
A push-off of the boundary into the interior of the band represents twice the homology class of the core.
Hence the boundary slope is $2\operatorname{lk}(K_{2,r},K)=2r$.
For $r=1$, we have $(b,m)=(1,1)$, and $T(2,1)$ is the unknot.
The satellite formula and (i) now give
\[
 \sigma_{K_{2,1}}(\theta)=\sigma_K(2\theta),\qquad
 \left|\sum_{0<\theta\le\pi}\beta(\theta)\sigma_K(2\theta)\right|
 =|f_\beta(K_{2,1})|\le C_{\beta,1,1}.
\]
Choose $0<x<\pi/2$ such that neither $x$ nor $\pi-x$ lies in the support of $\beta$.
For $0<\theta\le\pi$, we have
\[
 \cos(2\theta)<\cos(2x)\quad\Longleftrightarrow\quad x<\theta<\pi-x .
\]
Taking $K_g$ from Lemma~\ref{lem:halves} with $\Theta=\{2\theta\mid\beta(\theta)\ne0\}$ and $t=\cos(2x)$ gives
\[
 \left|\sum_{x<\theta<\pi-x}\beta(\theta)\right|
 \le\frac{C_{\beta,1,1}}{2g-2}\longrightarrow0\qquad(g\to\infty).
\]
Thus the sum vanishes.
Since $\beta$ has finite support, taking $x$ sufficiently close to $\pi/2$ gives $\beta(\pi/2)=0$.
For $0<\theta<\pi/2$, compare the sums for $x$ just below and just above $\theta$.
Only the terms at $\theta$ and $\pi-\theta$ drop out as $x$ increases past $\theta$.
Hence $\beta(\theta)+\beta(\pi-\theta)=0$.
The term at $\theta=\pi$ in $f_\beta(K_{2,1})$ vanishes because $\sigma_K(2\pi)=0$, so this argument imposes no condition on $\beta(\pi)$.

Now assume (ii).
Then $\beta(\pi/2)=-\beta(\pi/2)$, so $\beta(\pi/2)=0$. Hence we can pair the terms at $\theta$ and $\pi-\theta$.
Using $\sigma_K(0)=0$ for the endpoint term, we obtain (iii) with $a=\beta|_{(\pi/2,\pi]}$.
Given $a$ as in (iii), set
\[
 \alpha_\beta=\sum_{\pi/2<\theta\le\pi}a(\theta)\alpha(\theta),
 \qquad C_\beta=\sum_{\pi/2<\theta\le\pi}|a(\theta)|.
\]
Then (iv) follows from~\eqref{eq:circle} and the triangle inequality.
Finally, (iv) implies (i) with $C_{\beta,b,m}=C_\beta b+|m\alpha_\beta|$.

It remains to prove the uniqueness of $\alpha_\beta$ in~(iv).
For positive odd $r$, the standard M\"obius band bounded by $T(2,r)$ has $(b,m)=(1,r)$, so (iv) gives
$|f_\beta(T(2,r))-r\alpha_\beta|\le C_\beta$. Dividing by $r$ and letting $r\to\infty$, we obtain
\[
 \alpha_\beta=\lim_{\substack{r\to\infty\\r\text{ odd}}}\frac{f_\beta(T(2,r))}{r}.\qedhere
\]
\end{proof}

\Needspace{7\baselineskip}
\subsection{Sharp bounds for Fourier sums at equally spaced points}\label{subsec:fourier}
Let $\ell$ and $w$ be integers with $\ell\ge2$ and $0\le w<\ell$.
For $\theta\in\mathbb R$, set
\[
 \zeta_\ell=e^{2\pi\sqrt{-1}/\ell},\qquad
 \theta_j=\theta+\frac{2\pi j}{\ell},\qquad
 u_j=\zeta_\ell^{wj}\qquad(0\le j<\ell).
\]
We define the Fourier sum at frequency $w$ by
\begin{equation}\label{eq:fourier}
 \widehat\sigma_{\ell,w}(K;\theta)=\sum_{j=0}^{\ell-1}u_j\sigma_K(\theta_j).
\end{equation}
In particular, $\widehat\sigma_{2,1}(K;\theta)=\sigma_K^{\mathrm{ant}}(\theta)$.

\Needspace{8\baselineskip}
\begin{theorem}\label{thm:fourier}
\leavevmode
\begin{enumerate}\setlength\itemsep{3pt}
 \item[(I)]
 There exist a $2\pi$-periodic function $\alpha_{\ell,w}\colon\mathbb R\to\CC$ and a constant $C_{\ell,w}\ge0$ satisfying
 \begin{equation}\label{eq:fourbound}
  |\widehat\sigma_{\ell,w}(K;\theta)-m\alpha_{\ell,w}(\theta)|\le C_{\ell,w} b
 \end{equation}
 for every $\theta\in\mathbb R$ and every pair $(K,F)$ if and only if $\ell$ is even and $w$ is odd.
 \item[(II)]
 In parts (II) and (III), assume that $\ell$ is even and $w$ is odd.
 Fix $\theta$ and suppose that~\eqref{eq:fourbound} holds for every pair $(K,F)$.
 Then the coefficient $\alpha_{\ell,w}(\theta)$ is unique and does not depend on $C_{\ell,w}$. It is given by
 \begin{equation}\label{eq:fcoef}
  \alpha_{\ell,w}(\theta)=\frac12\sum_{j=0}^{\ell-1}u_j\alpha(\theta_j).
 \end{equation}
 In particular, $\alpha_{2,1}=\alpha$.
 Set
 \begin{equation}\label{eq:fbest}
  \ell_0=\frac{\ell}{\gcd(\ell,w)},\qquad
  C_{\ell,w}^{\min}=\frac{\ell}{\ell_0\sin(\pi/\ell_0)}.
 \end{equation}
 With this choice of $\alpha_{\ell,w}$, inequality~\eqref{eq:fourbound} holds for all $\theta,K,F$ with $C_{\ell,w}=C_{\ell,w}^{\min}$.
 \item[(III)]
 With $\alpha_{\ell,w}$ as in~\eqref{eq:fcoef}, fix $\theta\in\mathbb R$ and $m\in\ZZ$.
 Consider all pairs $(K,F)$ for which $F$ has boundary slope $2m$, allowing $b=b_1(F)$ to vary.
 Let $C(\theta,m)$ be the least $C\ge0$ for which~\eqref{eq:fourbound} holds with $C_{\ell,w}=C$ for all such pairs.
 Then
 \[
  C(\theta,m)=
  \begin{cases}
   C_{\ell,w}^{\min} &\bigl(\theta\not\equiv\pi/2\pmod{2\pi/\ell}\bigr),\\[2pt]
   C_{\ell,w}^{\min}\cos(\pi/\ell_0)&\bigl(\theta\equiv\pi/2\pmod{2\pi/\ell}\bigr).
  \end{cases}
 \]
 In particular, $C_{\ell,w}^{\min}$ is the best uniform constant for all $\theta,K,F$.
\end{enumerate}
\end{theorem}

We prove two lemmas before turning to Theorem~\ref{thm:fourier}.
Lemma~\ref{lem:polygon} gives the uniform upper bound in (II) and the sharper bound in (III) when $\theta\equiv\pi/2\pmod{2\pi/\ell}$.
For the lower bound on $C(\theta,m)$ in part (III), we use Lemma~\ref{lem:liftfour} to construct spanning surfaces for cable knots.

\Needspace{7\baselineskip}
\begin{lemma}\label{lem:polygon}
Suppose that $\ell$ is even and $w$ is odd.
For real numbers $0\le y_j\le1$, we have
\begin{equation}\label{eq:polygon}
 |z|\le C_{\ell,w}^{\min},\qquad z=\sum_{j=0}^{\ell-1}y_j u_j.
\end{equation}
Equality holds in~\eqref{eq:polygon} if and only if there is an open semicircle $A$ such that no $u_j$ is an endpoint of $A$ and $y_j=\mathbf{1}_A(u_j)$ for every $j$.
Here $\mathbf{1}_A$ denotes the indicator function of $A$.
If $\operatorname{Re}z=0$, then $|z|\le C_{\ell,w}^{\min}\cos(\pi/\ell_0)$.
\end{lemma}
\begin{proof}
Choose $(y_0,\ldots,y_{\ell-1})\in[0,1]^\ell$ to maximize $|z|$.
If we replace only the $j$th coordinate by $y_j+t\in[0,1]$, maximality gives
\[
 0\ge |z+tu_j|^2-|z|^2=2t\operatorname{Re}(\bar z u_j)+t^2 .
\]
If $\operatorname{Re}(\bar z u_j)\ge0$, then no $t>0$ is possible, so $y_j=1$.
Similarly, if $\operatorname{Re}(\bar z u_j)\le0$, then $y_j=0$.
Thus $\operatorname{Re}(\bar z u_j)$ never vanishes, and $z$ is the sum of the $u_j$ in the open semicircle $\{u\in S^1\mid\operatorname{Re}(\bar z u)>0\}$.

Since $\zeta_\ell^w$ has order $\ell_0$, each $\zeta_{\ell_0}^{\,i}$ with $0\le i<\ell_0$ occurs $\ell/\ell_0$ times among $u_0,\ldots,u_{\ell-1}$.
Moreover, $\ell_0$ is even because $\gcd(\ell,w)$ is odd.

Every open semicircle $A$ whose endpoints avoid all the $u_j$ contains one point from each antipodal pair.
These are $\ell_0/2$ distinct roots $\zeta_{\ell_0}^{\,i}$, consecutive in cyclic order.
Thus for some integer $r$,
\[
 \left|\sum_{j:\,u_j\in A}u_j\right|
 =\frac{\ell}{\ell_0}\left|\sum_{i=r}^{r+\ell_0/2-1}\zeta_{\ell_0}^{\,i}\right|
 =\frac{\ell}{\ell_0}\left|\frac{1-\zeta_{\ell_0}^{\,\ell_0/2}}{1-\zeta_{\ell_0}}\right|
 =C_{\ell,w}^{\min}.
\]
This proves~\eqref{eq:polygon} and characterizes equality.

Now let the $y_j\in[0,1]$ be arbitrary and suppose that $\operatorname{Re}z=0$.
Take indices modulo $\ell$ and set $S=\sum_{j:\,\operatorname{Im}u_j>0}u_j$.
Since $u_{-j}=\bar u_j$, we have
\[
 \operatorname{Im}z=\sum_{j:\,\operatorname{Im}u_j>0}(y_j-y_{-j})\operatorname{Im}u_j.
\]
Using $|y_j-y_{-j}|\le1$ and writing $\zeta=\zeta_{\ell_0}$, we obtain
\[
 |z|=|\operatorname{Im}z|\le\operatorname{Im}S\le|S|
 =\frac{\ell}{\ell_0}\left|\sum_{k=1}^{\ell_0/2-1}\zeta^k\right|
 =\frac{\ell}{\ell_0}\left|\frac{1+\zeta}{1-\zeta}\right|
 =C_{\ell,w}^{\min}\cos(\pi/\ell_0).
\]
The sum is empty when $\ell_0=2$.
\end{proof}

\Needspace{7\baselineskip}
\begin{lemma}\label{lem:liftfour}
Let $q$ be a positive odd integer.
If $K$ bounds a Seifert surface of genus $g$, then $K_{q,2}$ bounds a connected nonorientable surface with first Betti number $2g+1$ and boundary slope $2q$.
\end{lemma}
\begin{proof}
Let $S$ be the intersection of a genus-$g$ Seifert surface for $K$ with $E_K$.
Inside the tubular neighborhood of $K$, take a collar $T^2\times[0,1]$ of $\partial E_K$.
Place the preferred longitude $\lambda_0=\partial S$ on the outer torus and $K_{q,2}$ on the inner torus.
Use the product structure to identify the two boundary tori.
With respect to the basis $([\mu],[\lambda_0])$, the homology classes of $\lambda_0$ and $K_{q,2}$ have coordinates $(0,1)$ and $(2,q)$, respectively.
Under this identification, the two curves have minimal intersection number $2$.
By~\cite[Lemma~3.2]{Bartolini}, they cobound a once-punctured M\"obius band in $T^2\times[0,1]$.
Gluing this surface to $S$ along $\lambda_0$ gives a connected nonorientable surface $F'$ with
\[
 \partial F'=K_{q,2},\qquad \chi(F')=(1-2g)-1=-2g,\qquad b_1(F')=2g+1 .
\]
Take the inner torus to be $T^2\times\{1\}$. We may arrange that the punctured M\"obius band coincides with $K_{q,2}\times[1-\varepsilon,1]$ in $T^2\times[1-\varepsilon,1]$ for some $\varepsilon>0$.
Then a push-off of $K_{q,2}$ along $F'$ is isotopic in the complement of $K_{q,2}$ to a push-off on the inner torus.
Thus the boundary slope of $F'$ is the linking number of $K_{q,2}$ with its push-off on this torus, namely $2q$~\cite[\S 2.4]{Hedden}.
\end{proof}

\Needspace{7\baselineskip}
\begin{proof}[Proof of Theorem~\ref{thm:fourier}]
Fix $\theta$.
Since $\sigma_K$ is even and $2\pi$-periodic and $\sigma_K(0)=0$, we can write the Fourier sum~\eqref{eq:fourier} as $f_\beta(K)$ in Theorem~\ref{thm:linear}.
If~\eqref{eq:fourbound} holds for all pairs $(K,F)$ at this $\theta$, Theorem~\ref{thm:linear} shows that the coefficient $\alpha_{\ell,w}(\theta)$ is unique and that $\beta(\pi/2)=0$.
To prove necessity in (I), assume that~\eqref{eq:fourbound} holds for all $\theta$ and all pairs $(K,F)$. Take $\theta=\pi/2$.
By evenness and periodicity, only a term with $\theta_j=3\pi/2$ can cancel the contribution $u_0=1$ to $\beta(\pi/2)$.
Thus $\ell$ is even, and $u_{\ell/2}=(-1)^w=-1$ implies that $w$ is odd.

Conversely, suppose that $\ell$ is even and $w$ is odd, and define $\alpha_{\ell,w}(\theta)$ by~\eqref{eq:fcoef}.
In what follows, we take indices modulo $\ell$ and angles modulo $2\pi$.
By~\eqref{eq:circle},
\[
 y_j=\frac{b+\sigma_K^{\mathrm{ant}}(\theta_j)-m\alpha(\theta_j)}{2b}\in[0,1].
\]
Since $\theta_{j+\ell/2}=\theta_j+\pi$ and $u_{j+\ell/2}=-u_j$, pairing the terms at antipodal points gives
\[
 \sum_j u_j=0,\qquad
 \sum_j u_j\sigma_K^{\mathrm{ant}}(\theta_j)=2\widehat\sigma_{\ell,w}(K;\theta).
\]
Thus, by~\eqref{eq:fcoef} and Lemma~\ref{lem:polygon},
\begin{equation}\label{eq:fupper}
 z=\sum_j y_j u_j=\frac{\widehat\sigma_{\ell,w}(K;\theta)-m\alpha_{\ell,w}(\theta)}{b},
 \qquad |z|\le C_{\ell,w}^{\min}.
\end{equation}
This proves that the parity conditions in (I) suffice and completes the proof of (II).

\Needspace{8\baselineskip}
\medskip\noindent\textbf{A lower bound for $C(\theta,m)$.}
We now prove (III). Fix $\theta$ and $m$.
The following argument applies to either choice of winding number $q\in\{w,w+\ell\}$.
Choose $-1<t<0$ so close to $0$ that every negative value among the $\cos(q\theta_j)$ is less than $t$.
Apply Lemma~\ref{lem:halves} to the finite set $\{q\theta_j\}_j$ with this choice of $t$ to obtain knots $K_g$.
For each $g$, take the boundary connected sum of the surface for $(K_g)_{q,2}$ in Lemma~\ref{lem:liftfour} with $U_{m-q}$ from Section~\ref{subsec:antipodal}.
The resulting surface spans $J_g=(K_g)_{q,2}$ and has boundary slope $2m$ and first Betti number $2g+1+|m-q|$.
By the satellite formula and the choice of $t$,
\[
 \sigma_{J_g}(\theta_j)=\sigma_{T(q,2)}(\theta_j)+(2g-2)\mathbf{1}_{\{\cos(q\theta_j)<0\}} .
\]
For this fixed $q$, the first term on the right and $m\alpha_{\ell,w}(\theta)$ are independent of $g$. Hence
\begin{equation}\label{eq:sharp}
 C(\theta,m)\ge\lim_{g\to\infty}
 \frac{|\widehat\sigma_{\ell,w}(J_g;\theta)-m\alpha_{\ell,w}(\theta)|}{2g+1+|m-q|}
 =\left|\sum_{j:\,\cos(q\theta_j)<0}u_j\right|.
\end{equation}

\Needspace{6\baselineskip}
\medskip\noindent\textbf{The case $\theta\not\equiv\pi/2\pmod{2\pi/\ell}$.}
We show that $C(\theta,m)\ge C_{\ell,w}^{\min}$.
Set $v=e^{\sqrt{-1}(\theta-\pi/2)}$.
Since $v^\ell\ne1$ and $\gcd(w\ell_0,(w+\ell)\ell_0)=\ell$, we can choose $q\in\{w,w+\ell\}$ such that $v^{q\ell_0}\ne1$.
As $\ell_0$ is even and $u_j^{\ell_0}=1$, we have $v^q u_j\ne\pm1$ for every $j$.
The congruence $q\equiv w\pmod{\ell}$ gives $e^{\sqrt{-1}q\theta_j}=e^{\sqrt{-1}q\theta}u_j=(\sqrt{-1})^q v^q u_j$.
Since $q$ is odd, it follows that $\cos(q\theta_j)\ne0$.
The sum in~\eqref{eq:sharp} runs over the $u_j$ in the open semicircle $\{u\in S^1\mid\operatorname{Re}(e^{\sqrt{-1}q\theta}u)<0\}$.
Neither endpoint is among the $u_j$, so the equality case of Lemma~\ref{lem:polygon} gives $C(\theta,m)\ge C_{\ell,w}^{\min}$.

\Needspace{8\baselineskip}
\medskip\noindent\textbf{The case $\theta\equiv\pi/2\pmod{2\pi/\ell}$.}
Replacing $\theta$ by $\theta+2\pi/\ell$ shifts the $y_j$ cyclically and multiplies $z$ by $\zeta_\ell^{-w}$.
Thus $|z|$ in~\eqref{eq:fupper} is unchanged, so $C(\theta+2\pi/\ell,m)=C(\theta,m)$.
We may therefore take $\theta=\pi/2$ for both bounds.

For the upper bound, we show that $\operatorname{Re}z=0$.
Since $\sigma_K^{\mathrm{ant}}$ and $\alpha$ change sign under $x\mapsto\pi-x$, we have $y_{-j}=1-y_j$.
Thus
\[
 \bar z=\sum_j y_{-j}u_j=\sum_j(1-y_j)u_j=-z.
\]
Lemma~\ref{lem:polygon} now gives $|z|\le C_{\ell,w}^{\min}\cos(\pi/\ell_0)$, as required.

For the lower bound, take $q=w$ in~\eqref{eq:sharp}.
Set $S=\sum_{j:\,\operatorname{Im}u_j>0}u_j$ as in the proof of Lemma~\ref{lem:polygon}.
Since $\cos(w\theta_j)=-\sin(w\pi/2)\operatorname{Im}u_j$, the sum in~\eqref{eq:sharp} is either $S$ or $\bar S$.
Hence $C(\theta,m)\ge|S|=C_{\ell,w}^{\min}\cos(\pi/\ell_0)$.
\end{proof}

\begin{remark}\label{rem:strict}
If the uniform bound $C_{\ell,w}^{\min}$ in~\eqref{eq:fupper} is attained, Lemma~\ref{lem:polygon} implies that each $y_j$ is either $0$ or $1$.
It follows from~\eqref{eq:circle} that every $\theta_j$ lies in $\pi\ZZ$, so $\ell=2$, $w=1$, and $\theta\in\pi\ZZ$.
In this case, equality holds if and only if $|\sigma_K(\pi)+m|=b$.
For example, the standard M\"obius band for the unknot with $b=m=1$ attains equality.
\end{remark}

\Needspace{12\baselineskip}
\section{Applications to the concordance crosscap number}\label{sec:crosscap}
We write $K'\sim K$ to mean that $K'$ and $K$ are smoothly concordant.
Unless otherwise stated, all spanning surfaces in this section are compact, connected, and nonorientable.
As in the introduction, the crosscap number $\gamma_3(K)$ and the four-dimensional crosscap number $\gamma_4(K)$ are the minimum first Betti numbers of spanning surfaces for $K$ in $S^3$ and $B^4$, respectively.
In $B^4$ we require the surfaces to be smoothly and properly embedded.

Gluing a concordance annulus to a spanning surface in $B^4$ preserves the first Betti number.
Since we can use the annulus in either direction, $\gamma_4$ is a concordance invariant.
We can also push the interior of a spanning surface in $S^3$ into $B^4$.
Thus the concordance crosscap number $\gamma_c$, introduced by Zhang~\cite[Definition~2.3]{Zhang}, satisfies
\[
 \gamma_4(K)\le\gamma_c(K):=\min_{K'\sim K}\gamma_3(K')\le\gamma_3(K).
\]

\subsection{\texorpdfstring{A sufficient condition for $\gamma_c=\gamma_3$ in terms of two one-sided limits}{A sufficient condition for γ\_c = γ\_3 in terms of two one-sided limits}}\label{subsec:limits}
Let $K'\sim K$, and let $F\subset S^3$ be a spanning surface for $K'$ with first Betti number $b$ and boundary slope $2m$.
We use two one-sided limits of $\sigma_K^{\mathrm{ant}}$ to obtain a lower bound for $b$ that is independent of $K'$.
This gives a lower bound for $\gamma_c(K)$ as well.
Under the hypotheses of Proposition~\ref{prop:two-extreme}, we also determine the possible boundary slopes when $b$ is close to $\gamma_c(K)$.

The average of the right-hand limit $\sigma_K(\theta+0)$ and the left-hand limit $\sigma_K(\theta-0)$ is a concordance invariant.
This average agrees with $\sigma_K$ at all but finitely many points in each period~\cite[\S\S 2.1, 2.4]{Conway}.
Thus $\sigma_{K'}$ and $\sigma_K$ agree outside a finite set in each period.
Taking one-sided limits gives $\sigma_{K'}(\theta\pm0)=\sigma_K(\theta\pm0)$ for every $\theta$.

For $i=1,2$, choose $0\le\theta_i<\pi/2$ and $\varepsilon_i\in\{1,-1\}$, with $\varepsilon_i=1$ if $\theta_i=0$.
Set
\[
 s_i(K):=\begin{cases}
  \sigma_K^{\mathrm{ant}}(\theta_i+0)&(\varepsilon_i=1),\\
  \sigma_K^{\mathrm{ant}}(\theta_i-0)&(\varepsilon_i=-1),
 \end{cases}
 \qquad \alpha_i:=\alpha(\theta_i)=1-2\theta_i/\pi.
\]
We allow $\theta_1=\theta_2>0$ and $\varepsilon_1=-\varepsilon_2$, in which case $s_1(K)$ and $s_2(K)$ are the two one-sided limits at the same angle.
In all cases, $s_i(K')=s_i(K)$, and we have
\begin{equation}\label{eq:limit-bound}
 |s_i(K)-\alpha_i m|\le b,\qquad m\equiv b\pmod2.
\end{equation}
The inequality follows by applying~\eqref{eq:circle} to $F$ and taking the indicated one-sided limit.
To prove the congruence, let $S_{K'}$ be a Seifert surface for $K'$ and choose $U_m$ with $b_1(U_m)=|m|$ as in Section~\ref{subsec:antipodal}.
The surfaces $F$ and $S_{K'}\natural U_m$ have the same boundary and the same boundary slope.
By the proof of Proposition~\ref{prop:same-slope}, we can make them isotopic by adding tubes.
Each tube increases the first Betti number by $2$, so $b\equiv b_1(S_{K'})+|m|\equiv m\pmod2$.

Multiply the inequalities in~\eqref{eq:limit-bound} for $i=1$ and $i=2$ by $\alpha_2$ and $\alpha_1$, respectively. The triangle inequality then gives $|\alpha_2s_1(K)-\alpha_1s_2(K)|\le(\alpha_1+\alpha_2)b$. Since $\alpha_1,\alpha_2>0$, minimizing $b$ over all such surfaces $F$ and all $K'\sim K$ gives
\[
 \gamma_c(K)\ge
 \frac{|\alpha_2s_1(K)-\alpha_1s_2(K)|}{\alpha_1+\alpha_2}.
\]

\Needspace{7\baselineskip}
\begin{proposition}\label{prop:two-extreme}
Let $B$ be a positive integer and $M$ an integer.
Suppose that $\gamma_3(K)\le B$ and that there are two pairs $(\theta_i,\varepsilon_i)$ as above for which
\begin{equation}\label{eq:saturate}
 s_1(K)-\alpha_1 M\le-B,\qquad s_2(K)-\alpha_2 M\ge B.
\end{equation}
Then $\gamma_c(K)=\gamma_3(K)=B$.

Moreover, let $R>2$ be any real number such that $\theta_1,\theta_2\le\pi/R$.
For each integer $\ell$ with $0\le\ell<R-2$, consider the spanning surfaces $F\subset S^3$ with $\partial F\sim K$ and $b_1(F)=B+\ell$.
The set of their boundary slopes is
\begin{equation}\label{eq:slopes}
 \{\,2M-2\ell+4j\mid j=0,\ldots,\ell\,\}.
\end{equation}
Each of these slopes can be realized with $\partial F=K$.
\end{proposition}
\begin{proof}
For every spanning surface $F\subset S^3$ with $\partial F\sim K$, it follows from~\eqref{eq:limit-bound} and~\eqref{eq:saturate}~that
\begin{equation}\label{eq:slope-error}
 b-B\ge\max\{\alpha_1(m-M),\,\alpha_2(M-m)\}
 \ge\min\{\alpha_1,\alpha_2\}\,|m-M|.
\end{equation}
Since $\theta_i<\pi/2$, we have $\alpha_i>0$ for $i=1,2$.
Thus $b\ge B$, and if $b=B$, then $m=M$.
It follows that $B\le\gamma_c(K)\le\gamma_3(K)\le B$.
In particular, $K$ bounds a surface with $b_1=B$, and this surface has boundary slope $2M$.
Hence~\eqref{eq:limit-bound} gives $M\equiv B\pmod2$.

Now suppose that $\theta_1,\theta_2\le\pi/R$ and $b=B+\ell$ with $0\le\ell<R-2$.
Since $\alpha_i\ge1-2/R>0$, it follows from~\eqref{eq:slope-error} and $\ell<R-2$ that
\[
 \left(1-\frac2R\right)|m-M|\le\ell<\left(1-\frac2R\right)(\ell+2).
\]
Thus $|m-M|<\ell+2$.
By~\eqref{eq:limit-bound}, we have $m-M\equiv\ell\pmod2$, so $|m-M|\le\ell$.
To realize all these slopes, take the boundary connected sum of the surface with $b_1=B$ obtained above and $\ell$ standard M\"obius bands, each spanning the unknot.
Choose $j$ of the bands to have boundary slope $2$ and the rest to have boundary slope $-2$.
The resulting surface still spans $K$ and has first Betti number $B+\ell$ and boundary slope $2M-2\ell+4j$.
\end{proof}

Suppose that each of the knots $K_1,\ldots,K_d$ satisfies the hypotheses of Proposition~\ref{prop:two-extreme} with the same two pairs $(\theta_i,\varepsilon_i)$.
Write $B_j,M_j$ for the values of $B,M$ for $K_j$.
Then $K_1\#\cdots\#K_d$ satisfies the same hypotheses with $B=\sum_j B_j$ and $M=\sum_j M_j$.
This follows by taking the boundary connected sum of surfaces realizing $\gamma_3(K_1),\ldots,\gamma_3(K_d)$ and using the additivity of $s_i$.

\Needspace{22\baselineskip}
\subsection{Pretzel knots and Jabuka's conjecture}\label{subsec:pretzel}
Jabuka~\cite[Conjecture~1.11]{Jabuka} conjectured that for each integer $N\ge2$ there are infinitely many pretzel knots $K=P(a_1,\ldots,a_{N+1})$ with $\gamma_c(K)=N$, where the $a_i$ are nonzero and exactly one of them is even.
He proved the conjecture for $N=2,3$~\cite[Theorem~1.9]{Jabuka}.
Following Jabuka~\cite[\S 1.2]{JW}, we take right-handed half-twists to be positive.

\begin{theorem}\label{thm:pretzel}
Fix an odd integer $r\ge3$ and an integer $N\ge2$.
For the knots
\[
 P_k=P(2kr,\underbrace{r,\ldots,r}_{N\text{ copies}})\qquad(k=1,2,\ldots),
\]
the following statements hold.

\noindent\textup{(i)} For each $k$, we have $\gamma_c(P_k)=\gamma_3(P_k)=N$.
Set
\begin{equation}\label{eq:pretzel-M}
 M=\begin{cases}
 Nr & (N\text{ even}),\\
 (N+2k)r & (N\text{ odd}).
 \end{cases}
\end{equation}
The conclusion about boundary slopes in Proposition~\ref{prop:two-extreme} holds with $(B,R)=(N,r)$.
Explicitly, for each integer $0\le\ell<r-2$, the boundary slopes of spanning surfaces $F\subset S^3$ with $\partial F\sim P_k$ and $b_1(F)=N+\ell$ are precisely those in~\eqref{eq:slopes}. Each such slope is realized with $\partial F=P_k$.

\noindent\textup{(ii)} The classes $[P_1],[P_2],\ldots$ form a basis for a free abelian direct summand of the smooth knot concordance group.
\end{theorem}

For (i), we count the possible jump points of $\sigma_{P_k}$ in each of two intervals.
For (ii), we choose an angle $\beta_k$ for each $k$.
Of the first $k$ signatures $\sigma_{P_1},\ldots,\sigma_{P_k}$, only $\sigma_{P_k}$ jumps at $\beta_k$.

\begin{lemma}\label{lem:pretzel-roots}
For each $P_k$ in Theorem~\ref{thm:pretzel}, consider the equation
\[
 \Delta_{P_k}(e^{\sqrt{-1}\theta})=0.
\]

If $N$ is odd, the equation has exactly $k$ solutions in each of the intervals $(0,\pi/r)$ and $(\pi-\pi/r,\pi)$, all simple.
Let $\beta_k$ be the smallest solution in $(0,\pi/r)$.

If $N$ is even, the equation has no solutions in either of these intervals and exactly one solution in $(\pi/r,2\pi/r)$.
This solution is simple, and we denote it by $\beta_k$.

In either case, the angle $\beta_k$ satisfies
\[
 \Delta_{P_k}(e^{\sqrt{-1}\beta_k})=0,\qquad
 \Delta_{P_i}(e^{\sqrt{-1}\beta_k})\ne0\quad(1\le i<k).
\]
\end{lemma}
\begin{proof}
Set $t=e^{\sqrt{-1}\theta}$, where $0<\theta<\pi$ and $t^r\ne-1$.
In Belousov's formula \mbox{\cite[Theorem~1(1), (2)]{Belousov}}, take $n=N+1$, $q_1=2kr$, and $q_2=\cdots=q_n=r$.
For $\Delta_{P_k}(t)$, we use the representative given in case~(1) for even $N$ and in case~(2) for odd $N$.
Since $2t^r/(1+t^r)=1+\sqrt{-1}\tan(r\theta/2)$, we obtain
\begin{equation}\label{eq:pretzel-factor}
 \left(\frac{1+t}{1+t^r}\right)^N \Delta_{P_k}(t)
 =
 \begin{cases}
  \cos(kr\theta)-N\sin(kr\theta)\,\tan\frac{r\theta}{2}
    &(N\text{ odd}),\\[6pt]
  1+Nkr\sin\theta\,\tan\frac{r\theta}{2}
    &(N\text{ even}).
 \end{cases}
\end{equation}
The factor multiplying $\Delta_{P_k}(t)$ and the derivative $dt/d\theta$ are both nonzero.
Thus the zeros on the right have the same multiplicities as the corresponding zeros of $\Delta_{P_k}$.

Since $r$ is odd, $r(\theta+\pi-\pi/r)\equiv r\theta\pmod{2\pi}$.
Thus for $0<\theta<\pi/r$, the right-hand side of~\eqref{eq:pretzel-factor} takes the same value at $\theta$ and $\theta+\pi-\pi/r$ if $N$ is odd, and is positive at both points if $N$ is even.

Suppose first that $N$ is odd.
For $0<\theta<\pi/r$, set $a=N\tan(r\theta/2)$ and $\psi_k(\theta)=kr\theta+\arctan a$, taking the principal value of $\arctan$.
Then the right-hand side of~\eqref{eq:pretzel-factor} is
\begin{equation}\label{eq:pretzel-tan-odd}
 \cos(kr\theta)-a\sin(kr\theta)=\sqrt{1+a^2}\,\cos\psi_k(\theta).
\end{equation}
Since $\psi_k'>0$ and the range of $\psi_k$ is $\bigl(0,(k+\tfrac12)\pi\bigr)$, the function $\cos\psi_k(\theta)$ has exactly $k$ zeros, all simple.
At the smallest zero $\beta_k$, we have $0<\psi_i(\beta_k)<\psi_k(\beta_k)=\pi/2$ for $1\le i<k$.
Hence $\Delta_{P_i}(e^{\sqrt{-1}\beta_k})\ne0$ for all such $i$.

Now suppose that $N$ is even and $\pi/r<\theta<2\pi/r$.
Multiplying the right-hand side of~\eqref{eq:pretzel-factor} by $\tan((r\theta-\pi)/2)>0$ shows that $\Delta_{P_k}(e^{\sqrt{-1}\theta})=0$ has the same solutions, with the same multiplicities, as
\begin{equation}\label{eq:pretzel-tan-even}
 \tan\frac{r\theta-\pi}{2}=Nkr\sin\theta.
\end{equation}
Subtracting the right-hand side from the left gives a strictly convex function.
Its limit at the left endpoint is negative, and its limit at the right endpoint is $+\infty$.
At any zero, the derivative is at least the slope of the secant line from the left endpoint to that zero and is therefore positive.
Thus there is exactly one zero, and it is simple.
A solution of~\eqref{eq:pretzel-tan-even} also determines $k$ uniquely.
\end{proof}

\Needspace{7\baselineskip}
\begin{proof}[Proof of Theorem~\ref{thm:pretzel}]
Let $0<\theta<\pi$ and $\omega=e^{\sqrt{-1}\theta}$.
By Gilmer and Livingston~\cite[Theorems~2.3, 2.4]{GilmerLivingston}, the difference between the right- and left-hand limits of $\sigma_K$ at $\theta$ is even and vanishes unless $\omega$ is a zero of $\Delta_K$.
Moreover, if $\omega$ is a simple zero of $\Delta_K$, then
\begin{equation}\label{eq:jump-simple}
 \sigma_K(\theta+0)-\sigma_K(\theta-0)=\pm2.
\end{equation}

We first prove (i).
The standard spanning surface for $P_k$ consists of two disks joined by $N+1$ bands~\cite[Figure~2(b)]{Jabuka}.
The surface has first Betti number $N$.
It is nonorientable because exactly one band has an even number of half-twists.
Thus $\gamma_3(P_k)\le N$.
In Proposition~\ref{prop:two-extreme}, take $(\theta_1,\varepsilon_1)=(0,1)$ and $(\theta_2,\varepsilon_2)=(\pi/r,-1)$.
Since $\sigma_{P_k}$ vanishes near $0$ and is constant near $\pi$, we have $s_1(P_k)=-\sigma_{P_k}(\pi)$.
To apply Jabuka's formula~\cite[Theorem~1.18(1), (2)]{JW}, we move the even twist parameter $2kr$ to the last position by a cyclic permutation, which preserves the knot type.
In Jabuka's sign convention~\cite[Theorems~1.2 and~1.3]{JW}, the signed determinant of $P_k$ is $(1+2kN)r^N>0$.
When $N$ is even, the formula also involves the signed determinant of the pretzel link obtained by omitting $2kr$. This determinant is $Nr^{N-1}>0$.
Thus
\[
 s_1(P_k)=-\sigma_{P_k}(\pi)
 =\begin{cases}
 N(r-1)&(N\text{ even}),\\
 N(r-1)+2kr&(N\text{ odd})
 \end{cases}
 =M-N.
\]
To estimate $s_2(P_k)$, consider $\sigma_{P_k}(\theta)-\sigma_{P_k}(\pi-\theta)$ as $\theta$ increases from $0$ to $\pi/r$.
The two arguments run through $(0,\pi/r)$ and $(\pi-\pi/r,\pi)$ in opposite directions.
By Lemma~\ref{lem:pretzel-roots} and~\eqref{eq:pretzel-M}, each interval contains exactly $(M/r-N)/2$ zeros of $\Delta_{P_k}(e^{\sqrt{-1}\theta})$, all simple.
At each endpoint we take the limit from within the interval.
By~\eqref{eq:jump-simple}, each term changes by at most twice the number of zeros in its interval. Hence
\[
 s_2(P_k)\ge s_1(P_k)-4\cdot\frac{M/r-N}{2}.
\]
Since $\alpha_1=1$ and $\alpha_2=1-2/r$, we have
\[
 \begin{aligned}
  s_1(P_k)-\alpha_1 M
  &=(M-N)-M=-N,\\
  s_2(P_k)-\alpha_2 M
  &\ge M-N-2\left(\frac{M}{r}-N\right)
       -\left(1-\frac{2}{r}\right)M\\
  &=N.
 \end{aligned}
\]
Thus~\eqref{eq:saturate} and $\theta_i\le\pi/R$ hold with $(B,R)=(N,r)$, so (i) follows from Proposition~\ref{prop:two-extreme}.

\Needspace{7\baselineskip}
We now prove (ii).
Using the angles $\beta_k$ from Lemma~\ref{lem:pretzel-roots}, we define a homomorphism on the smooth knot concordance group $\mathcal C$ by
\[
 \Phi\colon\mathcal C\longrightarrow\bigoplus_{k\ge1}\ZZ,\qquad
 [K]\longmapsto\left(\frac{\sigma_K(\beta_k+0)-\sigma_K(\beta_k-0)}{2}\right)_{k\ge1}.
\]
Each component is an additive concordance invariant.
Since the $\beta_k$ are distinct and $\sigma_K$ has only finitely many jumps in each period, $\Phi([K])$ has finite support.

By Lemma~\ref{lem:pretzel-roots} and~\eqref{eq:jump-simple}, the $i$th component of $\Phi([P_i])$ is $\pm1$, and all components of index $i+1$ or greater vanish.
For each $n\ge1$, form the matrix with columns $\Phi([P_1]),\ldots,\Phi([P_n])$ in that order.
The first $n$ rows form an upper triangular matrix with determinant $\pm1$, and all remaining rows are zero.
Thus these columns form a basis for the subgroup $\ZZ^n$ supported in the first $n$ coordinates.
Since every element of the direct sum has finite support, the vectors $\Phi([P_i])$ form a basis of $\bigoplus_{k\ge1}\ZZ$.
The homomorphism $s\colon\bigoplus_{k\ge1}\ZZ\to\mathcal C$ defined by $s(\Phi([P_i]))=[P_i]$ satisfies $\Phi\circ s=\mathrm{Id}$.
Hence
\[
 \mathcal C=\left(\bigoplus_{k\ge1}\ZZ[P_k]\right)\oplus\ker\Phi. \qedhere
\]
\end{proof}

\Needspace{7\baselineskip}
\subsection{Cables with even winding number}\label{subsec:cable}

For coprime integers $p,r$ with $p>0$, let $J_{p,r}$ denote the $(p,r)$-cable of a knot $J$.
It represents $p[\lambda_0]+r[\mu]$ on $\partial E_J$ and has winding number $p$.

\begin{theorem}\label{thm:cable}
Let $h\ge1$ and $r>1$ be integers with $\gcd(2h,r)=1$, and let \mbox{$T=T(2h,r)$} be the corresponding torus knot.
For knots $J_1,\ldots,J_d$ with $d\ge1$, let $K=(J_1)_{2h,r}\#\cdots\#(J_d)_{2h,r}$ be the connected sum of their $(2h,r)$-cables. Then
\[
 \gamma_c(K)=\gamma_3(K)=d\,\gamma_3(T).
\]
Moreover, the conclusion about boundary slopes in Proposition~\ref{prop:two-extreme} holds with $(B,M,R)=(d\,\gamma_3(T),dhr,r)$.
Explicitly, for each integer $0\le\ell<r-2$, the boundary slopes of spanning surfaces $F\subset S^3$ with $\partial F\sim K$ and $b_1(F)=B+\ell$ are precisely those in~\eqref{eq:slopes}. Each such slope is realized with $\partial F=K$.
\end{theorem}

The satellite formula~\cite[Theorem~4.2.10]{Toffoli} holds at every point of the unit circle.
Since $2h(\theta+\pi)\equiv2h\theta\pmod{2\pi}$, we obtain the following identities for every knot $J$.
\begin{equation}\label{eq:cable-ant}
 \sigma_{J_{2h,r}}(\theta)=\sigma_T(\theta)+\sigma_J(2h\theta),\qquad
 \sigma^{\mathrm{ant}}_{J_{2h,r}}(\theta)=\sigma^{\mathrm{ant}}_T(\theta).
\end{equation}
To verify~\eqref{eq:saturate} in Proposition~\ref{prop:two-extreme} for a single cable, it therefore suffices to compute $s_1(T)$ and $s_2(T)$.

Let $[n]_{2h}$ denote the least nonnegative residue of $n$ modulo $2h$. As in equation~(A-1) of Gessel's appendix to~\cite{LRS}, set
\[
 G_k=G_k(r):=\frac{2h-1}{2}-\frac1h\sum_{j=0}^{h-1}[k+jr]_{2h}
 \qquad(k\in\ZZ).
\]
Teragaito~\cite[Theorem~1.1(1)]{Teragaito} showed that $\gamma_3(T)$ equals the nonorientable genus of the lens space $L(2h,r)$.
\par\Needspace{7\baselineskip}
To apply Gessel's formula, choose an integer $q$ with $1\le q\le h$ and $q\equiv\pm r\pmod{2h}$.
Replacing $r$ by $q$ preserves the nonorientable genus of the lens space~\cite[p.~95]{BW} and the maximum of $G_k$ over $k$.
Indeed, $G_k(r)$ depends only on $r$ modulo $2h$, and reversing the order of summation gives $G_k(-r)=G_{k-(h-1)r}(r)$ (see~\cite[(A-5)]{LRS}).
Gessel's formula~\cite[\S 7.1, immediately after~(7-5)]{LRS} therefore gives
\[
 \gamma_3(T)=2\max_{0\le k<2h}G_k.
\]
We now return to the original parameter $r$ to find an index $k$ at which $G_k(r)$ is maximal.
Since $r$ is odd, $hr\equiv h\pmod{2h}$. Canceling the common terms in the sums for $G_{k+r}$ and $G_k$, we obtain (cf.~\cite[(A-6)]{LRS})
\[
 G_{k+r}-G_k=\frac{[k]_{2h}-[k+h]_{2h}}{h}.
\]
Thus $G_{k+r}=G_k+1$ for $h\le k<2h$.
Since $G_k$ is $2h$-periodic in $k$, the maximum is attained at some $k$ with $0\le k<h$.

\Needspace{7\baselineskip}
\begin{lemma}\label{lem:cable-count}
Let $k$ be an integer with $0\le k<h$. In the notation of Section~\ref{subsec:limits}, set
\[
 (\theta_1,\varepsilon_1)=\left(\frac{k\pi}{hr},1\right),\qquad
 (\theta_2,\varepsilon_2)=\left(\frac{(h-k)\pi}{hr},-1\right).
\]
Then
\begin{equation}\label{eq:gessel-ends}
 s_1(T)-\alpha_1 hr=-2G_k,\qquad s_2(T)-\alpha_2 hr=2G_k.
\end{equation}
\end{lemma}
\begin{proof}
Set
\[
 E=\{ar+2hb\mid a,b\in\ZZ,\ 0<a<2h,\ 0<b<r\}.
\]
Since $\gcd(2h,r)=1$, each element of $E$ has a unique representation of this form.
For $0<u<2hr$ with $u,u+2hr\notin E$, the Borodzik--Oleszkiewicz lattice point formula~\cite[Proposition~1.1]{BO} gives
\begin{equation}\label{eq:torus-count}
 \sigma_T\left(\frac{\pi u}{hr}\right)
 =(2h-1)(r-1)-2\#\bigl(E\cap(u,u+2hr)\bigr).
\end{equation}
Let $0<t<h$ with $t\notin\ZZ$, and set $I=(t,t+2hr)$.
Let $P$ and $C$ be the subsets of $E$ defined by $a<h$ and $a=h$, respectively. Then
\[
 E=P\sqcup(P+hr)\sqcup C.
\]
Translation by $hr$ gives $\#\bigl((P+hr)\cap(I+hr)\bigr)=\#(P\cap I)$. We also have $C\subset I+hr$.
Applying~\eqref{eq:torus-count} at $u=t$ and $u=t+hr$, we obtain
\[
 \begin{aligned}
 \frac12\sigma_T^{\mathrm{ant}}\left(\frac{\pi t}{hr}\right)
 &=\#\bigl(E\cap(I+hr)\bigr)-\#(E\cap I)\\
 &=\#\bigl(P\cap(I+hr)\bigr)-\#\bigl(P\cap(I-hr)\bigr)+\#(C\setminus I).
 \end{aligned}
\]
Set $A_0=P\cap(t,t+hr)$. Since $P\subset(t,t+3hr)$ and $t+hr\notin\ZZ$, we have
\[
 P\cap(I+hr)=P\setminus A_0,\qquad P\cap(I-hr)=A_0.
\]
Let $b$ be any integer with $0<b<r$.
Since $r$ is odd and $0<t<h$, we have
\[
 hr+2hb\in I\iff 2hb<hr+t\iff b<r/2.
\]
Thus $\#(C\setminus I)=(r-1)/2$. Combining this with $\#P=(h-1)(r-1)$ gives
\[
 \frac12\sigma_T^{\mathrm{ant}}\left(\frac{\pi t}{hr}\right)
 =\#P-2\#A_0+\#(C\setminus I)
 =\frac{(2h-1)(r-1)}2-2\#A_0.
\]

To count the points of $A_0$, set $j=h-a$ and define
\[
 D=\{(j,b)\in\ZZ^2\mid 0<j<h,\ 0<b<r/2\},\qquad
 N(t)=\{(j,b)\in D\mid 2hb-jr<t\}.
\]
For $0<j<h$, the inequality $2hb-jr<t$ implies $2hb<jr+t<hr+t$. Since $t<h$ and $r$ is odd, this gives $b<r/2$.
Thus the map
\[
 N(t)\xrightarrow{\ \sim\ }A_0,\qquad
 (j,b)\longmapsto (h-j)r+2hb=hr+(2hb-jr)
\]
is a bijection with inverse $ar+2hb\mapsto(h-a,b)$.
It follows that
\begin{equation}\label{eq:cable-floor}
 \sigma_T^{\mathrm{ant}}\left(\frac{\pi t}{hr}\right)
 =(2h-1)(r-1)-4\#N(t).
\end{equation}

If $k<t<k+1$, then $2hb-jr<t$ is equivalent to $2hb\le jr+k$.
For each $j$, we count the positive multiples of $2h$ that are at most $jr+k$. This gives
\[
 \begin{aligned}
 2h\,\#N(t)&=\sum_{j=0}^{h-1}\bigl(jr+k-[jr+k]_{2h}\bigr)\\
       &=\frac{rh(h-1)}2+hk-h\left(\frac{2h-1}2-G_k\right).
 \end{aligned}
\]
The term with $j=0$ is $0$ because $k<h$.
Substituting the resulting expression for $\#N(t)$ into~\eqref{eq:cable-floor} and letting $t\to k+0$, we obtain
\[
 s_1(T)=hr-2k-2G_k=\alpha_1hr-2G_k.
\]

To compute the second limit, consider the involution $\nu(j,b)=(h-j,(r+1)/2-b)$ on $D$.
Under this involution, $2hb-jr$ becomes $h-(2hb-jr)$.
Since $t\notin\ZZ$, we have
\[
 \nu\bigl(N(h-t)\bigr)=D\setminus N(t),\qquad
 \#N(t)+\#N(h-t)=\#D=\frac{(h-1)(r-1)}2.
\]
We now add the two instances of~\eqref{eq:cable-floor} for $t$ and $h-t$.
As $t\to k+0$, we have \mbox{$h-t\to(h-k)-0$}, so
\[
 s_1(T)+s_2(T)=2h(r-1)=(\alpha_1+\alpha_2)hr.
\]
Combining this identity with the first equality in~\eqref{eq:gessel-ends} gives the second.
\end{proof}

\begin{proof}[Proof of Theorem~\ref{thm:cable}]
By Teragaito's construction~\cite[proof of Theorem~1.1(1)]{Teragaito}, we can choose a spanning surface for $T$ that lies in the standard solid torus and realizes $\gamma_3(T)$.
For any knot $J$, identify this solid torus with a tubular neighborhood of $J$, preserving the orientation and the preferred longitude.
The image of the surface spans $J_{2h,r}$.
Thus \mbox{$\gamma_3(J_{2h,r})\le\gamma_3(T)$}.

Choose $0\le k<h$ such that $2G_k=\gamma_3(T)$.
Both angles $\theta_1,\theta_2$ in Lemma~\ref{lem:cable-count} are at most $\pi/r$.
With $(B,M,R)=(\gamma_3(T),hr,r)$, equations~\eqref{eq:cable-ant} and~\eqref{eq:gessel-ends} show that each cable $(J_i)_{2h,r}$ satisfies both inequalities in~\eqref{eq:saturate} with equality.
Proposition~\ref{prop:two-extreme} and the subsequent discussion of connected sums now give the result.
\end{proof}

\Needspace{14\baselineskip}
\medskip
Jabuka~\cite[Question~1.12]{Jabuka} asked whether $\gamma_3-\gamma_c$ and $\gamma_c-\gamma_4$ can be made arbitrarily large simultaneously.
We answer this question by adding a slice summand to a connected sum of copies of $T(4,3)$.

\begin{corollary}\label{cor:jabuka}
Let $T=T(4,3)$, and let $-T$ be the mirror image of $T$ with the orientation reversed.
Write $\#^n J$ for the connected sum of $n$ copies of a knot $J$.
For each positive integer $n$, set $K_n=\#^n(T\mathbin{\#}T\mathbin{\#}(-T))$. Then
\[
 \gamma_3(K_n)=6n,\qquad \gamma_c(K_n)=2n,\qquad \gamma_4(K_n)\le n .
\]
In particular, $\gamma_3(K_n)-\gamma_c(K_n)=4n$ and $\gamma_c(K_n)-\gamma_4(K_n)\ge n$.
\end{corollary}
\begin{proof}
For $(h,r)=(2,3)$, we have $G_0=0$ and $G_1=1$, so $\gamma_3(T)=2\max\{G_0,G_1\}=2$.
The $(4,3)$-cable of the unknot is $T$.
Since $\gcd(4,3)=1$, we may apply Theorem~\ref{thm:cable} with $d=n$ and all $J_i$ equal to the unknot.
This gives
\[
 \gamma_c(\#^n T)=n\,\gamma_3(T)=2n .
\]
Jabuka and Van Cott~\cite[Example~3.1]{JVC} construct a smoothly and properly embedded M\"obius band in $B^4$ with boundary $T$.
The boundary connected sum of $n$ copies of this band is a nonorientable surface with boundary $\#^n T$ and first Betti number $n$.

Since $T\mathbin{\#}(-T)$ is slice, $K_n\sim\#^n T$. Hence
\[
 \gamma_c(K_n)=\gamma_c(\#^n T)=2n,\qquad
 \gamma_4(K_n)=\gamma_4(\#^n T)\le n .
\]
In particular, $K_n$ is nontrivial since $\gamma_c(K_n)>1$.

Reflecting a spanning surface preserves its first Betti number, so $\gamma_3(-T)=\gamma_3(T)=2$.
Thus all $3n$ summands of $K_n$ are nontrivial and have crosscap number at most $2$.
Murakami and Yasuhara's additivity result~\cite[Corollary~4.5]{MY} therefore gives
\[
 \gamma_3(K_n)=2n\,\gamma_3(T)+n\,\gamma_3(-T)=6n .\qedhere
\]
\end{proof}

\Needspace{7\baselineskip}
\appendix
\section{\texorpdfstring{Computing $\sgn h_{U_m}$ for a surface spanning the unknot}{Computing sign h\_(U\_m) for a surface spanning the unknot}}\label{sec:unknot}

\begin{proposition}\label{prop:unknot}
Let $m\in\ZZ$, and let $U_m$ be a connected surface that spans the unknot and has boundary slope $2m$.
For $0<\theta<\pi$ and $\omega=e^{\sqrt{-1}\theta}$, we have $-\sgn h_{U_m}(\omega)=\kappa_m(\theta)$.
\end{proposition}
\begin{proof}
Fix $\theta$ and set $c_m=-\sgn h_{U_m}(\omega)$ and $x=\theta/\pi$.
By Proposition~\ref{prop:same-slope}, $c_m$ is independent of the choice of $U_m$.
Taking $U_0$ to be a disk gives $c_0=0$.
Suppose now that $m\ne0$.
We first show that $|c_m-m(1-2x)|\le1$.

The boundary connected sum $U_m\natural U_n$ spans the unknot and has boundary slope $2(m+n)$.
Hence Propositions~\ref{prop:flow-add} and~\ref{prop:same-slope} give
\[
 |c_{m+n}-c_m-c_n|\le1 \qquad(m,n\in\ZZ).
\]
Taking $n=jm$, we see that consecutive terms of the sequence $c_{jm}-jc_m$, indexed by $j\in\ZZ$, differ by at most $1$.
The term with $j=0$ is zero, so
\[
 |c_{rm}-rc_m|\le |r|\qquad(r\in\ZZ).
\]
For $r>0$, the triangle inequality and the same estimate with $m$ and $r$ interchanged give
\begin{equation}\label{eq:unknot-comparison}
 |rc_m-mc_r|
 \le |rc_m-c_{rm}|+|c_{mr}-mc_r|
 \le r+|m|.
\end{equation}
Thus, for fixed $m$, it suffices to show that $c_r/r\to1-2x$ along some sequence $r\to\infty$.

Consider odd integers $r>1$ for which $rx\notin\ZZ$.
There are infinitely many such $r$ since consecutive odd integers are coprime and $0<x<1$.
Let $B_r$ be the standard M\"obius band spanning $T(2,r)$.
Orient its core $a$ so that $[\partial B_r]=2[a]$.
The boundary slope of $B_r$ is then $2\operatorname{lk}(\partial B_r,a)=2r$.
By Proposition~\ref{prop:dim}, $h_{B_r}(\omega)=0$.
Applying~\eqref{eq:split-sign} to $B_r$ and using Proposition~\ref{prop:seifert}, we obtain
\[
 c_r
 =\sigma_{T(2,r)}(\theta)-\sigma_{T(2,r)}(\theta+\pi)
 =\sigma_{T(2,r)}(\pi x)-\sigma_{T(2,r)}(\pi(1-x)).
\]
The last equality follows from the evenness and $2\pi$-periodicity of the signature.
For \mbox{$y\in\{x,1-x\}$}, we have $0<y<1$ and $r(1+y)/2\notin\ZZ$.
By the lattice point formula of Borodzik and Oleszkiewicz~\cite[Proposition~1.1]{BO}, $\sigma_{T(2,r)}(\pi y)$ is $r-1$ minus twice the number of points $1/2+j/r$ $(1\le j\le r-1)$ in $(y/2,1+y/2)$.
Such a point lies in $(y/2,1+y/2)$ exactly when $j<r(1+y)/2$.
It follows that
\[
 \sigma_{T(2,r)}(\pi y)=r-1-2\lfloor r(1+y)/2\rfloor .
\]
Along this sequence of odd integers, $\sigma_{T(2,r)}(\pi y)/r\to-y$, so $c_r/r\to-x+(1-x)=1-2x$.
Dividing~\eqref{eq:unknot-comparison} by $r$ and letting $r\to\infty$ along this sequence gives $|c_m-m(1-2x)|\le1$.

\Needspace{10\baselineskip}
We next determine the parity of $c_m$.
As in Section~\ref{subsec:antipodal}, choose $U_m$ with $b_1(U_m)=|m|$.
The double cyclic cover $E_2$ of the unknot exterior is a solid torus.
A lift of $\mu^2$ generates $\pi_1(E_2)$. Since $\rho_\omega(\mu^2)=\omega^2\ne1$, we have $H_1(E_2;\CC_\omega)=0$.
The signature of a Hermitian form has the same parity as its rank, and $|m|\equiv m\pmod2$.
Since $\omega^{2m}=1$ if and only if $mx\in\ZZ$, Proposition~\ref{prop:dim} gives
\[
 c_m\equiv\operatorname{rank} h_{U_m}(\omega)
 \equiv\begin{cases}m&mx\in\ZZ,\\m-1&mx\notin\ZZ\end{cases}
 \equiv m-\lfloor mx\rfloor-\lceil mx\rceil \pmod2 .
\]
Thus $c_m-\kappa_m(\theta)$ is even.
On the other hand,
\[
 |c_m-\kappa_m(\theta)|
 \le 1+|2mx-\lfloor mx\rfloor-\lceil mx\rceil|<2 .
\]
The left-hand side must therefore be zero.
\end{proof}

\Needspace{7\baselineskip}
\pdfbookmark[1]{References}{bibliography}
\begingroup
\raggedright
\let\originalbibliography\thebibliography
\renewcommand{\thebibliography}[1]{%
  \originalbibliography{#1}%
  \setlength{\itemsep}{1pt plus 1pt}%
  \setlength{\parskip}{0.5pt plus 1pt minus 0.5pt}%
  \interlinepenalty=10000\relax
}
\bibliographystyle{amsplain}
\bibliography{references}
\endgroup

\end{document}